\documentclass[reqno, 12pt]{amsart}

\usepackage{mathrsfs}
\usepackage{amscd}
\usepackage{amsmath}
\usepackage{latexsym}
\usepackage{amsfonts}
\usepackage{amssymb}
\usepackage{amsthm}
\usepackage{graphicx}
\usepackage{hyperref}
\usepackage{makecell}
\usepackage{array}
\usepackage{booktabs}
\usepackage{multirow}
\usepackage{color,xcolor}

\newtheorem{theorem}{Theorem}[section]
\newtheorem{proposition}[theorem]{Proposition}

\newtheorem{lemma}[theorem]{Lemma}

\newtheorem{definition}[theorem]{Definition}

\newtheorem{remark}[theorem]{Remark}

\newcommand\C{\mathbb{C}}

\newcommand\R{\mathbb{R}}

\numberwithin{equation}{section}

\title[Stability estimates for the magnetic Schr\"odinger equation]{Stability estimates for the magnetic Schr\"odinger equation 
with partial data}
 \author[Xiaomeng Zhao]{Xiaomeng Zhao}
\address{Department of Mathematics,
Tianjin University of Finance and Economics, 
Tianjin, 300222, China}
\email{zhaoxm@tjufe.edu.cn}

 \author[Ganghua Yuan]{Ganghua Yuan}
\address{KLAS, School of Mathematics and Statistics, Northeast Normal University,
Changchun, Jilin, 130024, China}
\email{yuangh925@nenu.edu.cn}

\begin{document}

\begin{abstract}

In this paper, we study the inverse boundary value problem of stably determining the
magnetic field and the electric potential of the magnetic Schr\"odinger equation 
from the Dirichlet-to-Neumann map when  all input Dirichlet data supported on an open
subset  that is slightly larger than
half of the boundary
 and all the corresponding Neumann data measured on arbitrary open subset   of the
boundary. We obtain  log-log-type estimate for the electric potential in a bounded domain with smooth boundary in $\R^3$. 
If the domain is a ball, we obtain log-log-type estimate for the
magnetic field and log-log-log-type estimate for the electric potential.  

\end{abstract}

\maketitle

\section{Introduction}

Let $\Omega\subset \mathbb{R}^3$  be a bounded domain with smooth boundary $\partial\Omega$. We consider the following magnetic Schr\"odinger operator:
\begin{equation}
\mathscr{L}_{A,q}: = D^2 + A\cdot D + D\cdot A + |A|^2 +q,
\end{equation}
where  $|A|^2=A\cdot A$, $D=-{\rm i} \nabla$, $D^2=D\cdot D$ and $A=(  a_1, a_2, a_3)\in W^{1,\infty}\left(\overline\Omega; \mathbb{R}^3 \right)$ and $q\in L^{\infty}\left(\overline \Omega; \mathbb{R} \right) $ denote the magnetic and electric potentials, respectively. We assume throughout that  for $(A,q)$ under consideration $0$ is not an eigenvalue of the operator $\mathscr{L}_{A,q}$. Let $\Gamma_D$ and $\Gamma_N$ be two arbitrary and nonempty subsets of $\partial\Omega$ and let $f\in H_{\Gamma_D}^{\frac{1}{2}}(\partial \Omega)$, the space  consisting of all $f\in H^{\frac{1}{2}}(\partial\Omega)$ such that ${\rm supp}f\subset \Gamma_D$. Then the Dirichlet problem
\begin{align*}
     \begin{cases}
            \mathscr{L}_{A,q}u=0  &\quad \hbox{ in }  \Omega,  
					\\
					 u = f  &\quad  \hbox{ on }  \partial \Omega.
     \end{cases}
\end{align*}
has a unique solution $u\in H^{1}(\Omega)$ and we can introduce the Dirichlet-to-Neumann (DtN) map:
\begin{align*}
\Lambda_{A,q}^{\Gamma_D,\Gamma_N}: H_{\Gamma_D}^{\frac{1}{2}}(\partial \Omega)&\rightarrow H^{-\frac{1}{2}}(\Gamma_N)\\
f &\mapsto (\partial_\nu +{\rm  i}A\cdot \nu)u|_{\Gamma_N},
\end{align*}
where $\nu(x)$ is the outer unit normal of $x\in \partial\Omega$.

The inverse boundary value problem (IBVP) under consideration is to recover information about the magnetic and
electric potentials from the DtN map. This
is the typical problem where one wishes to know the interior properties of a medium by making
measurements at the boundary. It is related to the extensively studied inverse conductivity
problem of Calder\'on \cite{calderon2006inverse} with $A\equiv0$. 

According to the choice of the sets $\Gamma_D$ and $\Gamma_N$, we can mainly distinguish two classes of IBVPs:

\begin{itemize}
\item Full data. When $\Gamma_D=\Gamma_N=\partial\Omega$.
\item Partial data. Either, $\Gamma_D\neq \partial\Omega$ or $\Gamma_N\neq  \partial \Omega$ are nonempty sets.
\end{itemize}

In the absence of a magnetic potential ($A \equiv  0$),  we give some references but the list is not at all complete. This kind of problem was formulated by Calder\'on \cite{calderon2006inverse}.
 Later on, the fundamental work by  \cite{sylvester1987global} proved the global uniqueness for the inverse potential problem when $\Gamma_D=\Gamma_N=\partial\Omega$ by constructing almost complex exponential solutions, which also yields the global uniqueness of the inverse conductivity problem. Important progress on the partial data problem has been achieved by  \cite{ammari2004reconstruction}, \cite{isakov2007uniqueness}, \cite{bukhgeim2002recovering}, \cite{sjostrand2007calderon}, \cite{kenig2014calderon}, \cite{krupchyk2016calderon},
\cite{krupchyk2019partial},
 \cite{kian2023partial}, \cite{zhao2023stability}, 
 see \cite{kenig2014recent} for a review.
Logarithmic stability estimates complementing the uniqueness result of \cite{ammari2004reconstruction}, were proved in \cite{fathallah2007stability}, see also \cite{joud2009stability}, \cite{alessandrini2012single}, \cite{ruland2019quantitative} and \cite{bellassoued2021stably}, while for the uniqueness result of \cite{isakov2007uniqueness}, logarithmic stability estimates were obtained in \cite{heck2016optimal}. For the uniqueness results of \cite{bukhgeim2002recovering} and \cite{sjostrand2007calderon}, the log-log-type stability estimates were established in \cite{heck2006stability}, and in \cite{caro2016sef}, \cite{caro2014stability}, respectively.

In the presence of a magnetic potential ($A \not\equiv  0$), as it was noted in \cite{sun1993an}, there
exists a gauge invariance of the DtN map $\Lambda^{\partial\Omega, \partial\Omega}_{A,q}$. To be specific, if $\varphi\in C^1(\overline{\Omega})$ is a real-valued function with $\varphi |_{\partial\Omega}=0$, then one has $\Lambda^{\partial\Omega,\partial\Omega}_{A,q}= \Lambda^{\partial\Omega,\partial\Omega}_{A+\nabla \varphi, q}$. Hence,  we only expect to recover the magnetic field $dA$ and  the electric
potential $q$. Here we consider $A$ as a $1$-form and then $dA$ as a $2$-form, more precisely: 
\[
A=\sum_{j=1}^{3}a_jdx_j \quad \text{and}\quad dA= \sum_{1\leq j<k\leq 3}\left( \partial_{x_j}a_k-\partial_{x_k}a_j  \right) d_{x_j}\wedge d_{x_k}.
\]
We first briefly mention the results concerning to full data.  \cite{sun1993an} proved identifiability under the assumption of the
smallness of the magnetic potential in a suitable space. In \cite{nakamura1995global}, they removed the smallness condition by assuming $C^2$-compactly
supported magnetic potential and $L^\infty$ electric potential. For these cases, stability
estimates were derived in \cite{tzou2008stability}. The previous full data identifiability results
were extended in \cite{krupchyk2014} for both, magnetic and electric
potentials in $L^\infty$. The corresponding stability estimates were derived in \cite{caro2015stability}.
For the partial data case, in 
\cite{ferreira2007}, they 
 prove that knowledge of the
Cauchy data, measured 
on possibly very small subsets of the boundary, determines uniquely the magnetic field $dA$  and
the electric potential $q$.  This uniqueness result was extended in \cite{chung2014partial}. Roughly speaking, they proved that restricting the domain of the DtN map to functions supported on particular subsets of the boundary and measuring the output on the rest of the boundary determines $dA$  and $q$. The author in 
\cite{joud2009stability} showed the stability estimates of determining $dA$  and $q$ 
from the DtN map when the boundary measurement is taken
on any open subset  of the boundary.
In \cite{tzou2008stability}, Tzou proved a log-log-type estimate which shows $dA$ and $q$ depend stably on the DtN  
map  when the boundary measurement is taken on a subset that is slightly larger than
half of the boundary. This stability result was extended in \cite{potenciano2016stability}, with an additional condition similar  to \cite{chung2014partial},
that is, they  considered the support constraint on particular subsets of the boundary. 
More recently, \cite{potenciano2022stability} proved stability estimates  from measurements on open subsets of the boundary, which are quantitative versions
of the uniqueness results obtained by \cite{ferreira2007}.

 In this paper, we consider the partial data case that
the input Dirichlet data is supported on an open subset  which is slightly larger than half of the boundary and the boundary measurement (Neumann data) is taken on arbitrary open subset  of the boundary. Those two subsets can be disjoint.
To derive the results,  we  construct complex geometric optics (CGO) solutions 
with support constraint on the boundary by using  the attenuated geodesic ray transform and coordinates from $\Omega$ to a compact subset of $\C \times S^1$.  By utilizing the new CGO solutions and the CGO solutions introduced in \cite{potenciano2022stability},  we reconstruct the magnetic field $dA$ and the electric potential $q$ of the magnetic Schr\"odinger equation 
from the DtN map.  When $\Omega$ is
a bounded domain with smooth boundary in $\R^3$, we obtain  log-log-type estimate for the electric potential $q$. When $\Omega$ is a ball, we obtain log-log-type estimate for the
magnetic field $dA$ and log-log-log-type estimate for the electric potential $q$.

Note that in our case, the boundary measurement 
 can be taken on an arbitrary small open subset of the boundary by assuming that the potentials are known in a
neighborhood of  the boundary.
While in other references (e.g.\cite{sjostrand2007calderon}, \cite{potenciano2022stability}), they need to assume $\Omega$ is convex to achieve it. There are also some works (e.g.\cite{joud2009stability},
\cite{krupchyk2019stability})  measured on any open subset of the boundary under the same assumption. However,
their input subboundary is the whole boundary, our input subboundary is slightly larger than half of the boundary.  Thus, 
our input subboundary and output subboundary can be disjoint.
In general, they should be separated  (e.g., \cite{imanuvilov2011inverse}) in 
practical applications.

 In order to state our results more fully, we need to describe the subsets of the boundary involved.
Assume that $x_0$ is not in the closure of the convex hull of $\Omega$, and define the front and back of $\partial\Omega$ (with respect to $x_0$) by
 $$\partial \Omega_{-}(x_0):= \left \{    x\in \partial\Omega   : \left \langle x-x_0, \nu(x) \right \rangle \leq 0 \right \},$$
 $$ \partial \Omega_{+}(x_0):= \left \{    x\in \partial\Omega   :  \left \langle x-x_0, \nu(x) \right \rangle \geq 0 \right \},
$$
 where $\nu (x)$ is the outward unit normal at $x$.  Without loss of generality, we assume that $x_0=0$ in this paper.
 Let $\Gamma_-\subset\partial\Omega$ be a neighborhood of $\partial\Omega_-(0)$, and let $\Gamma_+\subset\partial\Omega_+(0)$ be a neighborhood of $
 \partial\Omega_+(0)$. Set
$\Gamma_+^c:=\partial\Omega\backslash\Gamma_+$.
Let  $\Gamma_0$ be a non-empty open subset of  $\partial\Omega$.

In this paper, we consider the following DtN map:
\begin{align*}
\Lambda_{A,q}^{\Gamma_+,\Gamma_0}: H_{\Gamma_+}^{\frac{1}{2}}(\partial \Omega)&\rightarrow H^{-\frac{1}{2}}(\Gamma_0)\\
f &\mapsto (\partial_\nu +{\rm  i}A\cdot \nu)u|_{\Gamma_0}.
\end{align*}
Denote the operator norm as $\|\Lambda_{A,q}^{\Gamma_+,\Gamma_0}\|$.

Let $\omega\subset \Omega$ be a given arbitrary neighborhood of the boundary $\partial\Omega$.  
 For a given $M>0$, we consider
  the  admissible set of unknown coefficients $A$ and $q$
 \begin{align*}
 	\mathscr{A}(\Omega, M, \omega)= \left \{ A \in  C^{2}(\overline\Omega; \mathbb{R}^3) :    \| A \|_{C^2(\overline\Omega)} \leq M, ~A=A_0~ {\rm in}~\omega \right \}.
 \end{align*}
and 
\begin{align*}
	\mathscr{Q}(\Omega, M, \omega)= \left \{ q \in  L^\infty \cap H^\varepsilon(\Omega; \mathbb{R}):  \| q  \|_{L^\infty(\Omega)} + \left \|  q \right \|_{H^\varepsilon(\Omega)}\leq M, ~q=q_0~ {\rm in}~\omega \right \},
\end{align*} 
where $\varepsilon\in(0,\frac{1}{2})$, $A_0=A_0(x)$ and $q_0=q_0(x)$ are smooth functions in $\omega$.

With these definitions at hand, we can now formulate our stability results.
 \begin{theorem}\label{th1}
 Let $\Omega\subset\mathbb R^3$ be a bounded domain with smooth boundary and let  $\Gamma_+,\Gamma_0,\omega$ be as above.   Then, there exists a constant $C>0$ such that for all $ A \in  C^{2}(\overline\Omega; \mathbb{R}^3),q_1,q_2\in \mathscr{Q}(\Omega, M, \omega) $ and $0<\|\Lambda_{A,q_1}^{\Gamma_+,\Gamma_0}-\Lambda_{A,q_2}^{\Gamma_+,\Gamma_0}\|<1$, we have
\begin{align*}
\|q_1-q_2\|_{L^2(\Omega)}\leq C \left | \log \left | \log  \|\Lambda_{A,q_1}^{\Gamma_+,\Gamma_0}-\Lambda_{A,q_2}^{\Gamma_+,\Gamma_0}\|  \right |\right |  ^{-\frac{\varepsilon}{3(\varepsilon+1)}},
\end{align*}
where $\varepsilon\in(0,\frac{1}{2})$. 
\end{theorem}

\begin{theorem}\label{th2}
Let $\Omega\subset\mathbb R^3$ be a bounded ball and let  $\Gamma_+,\Gamma_0,\omega$ be as above.   Then, there exists a constant $C>0$ such that for all $ A_1, A_2 \in  \mathscr{A}(\Omega, M, \omega)$, $q_1,q_2\in \mathscr{Q}(\Omega, M, \omega) $ and $0<\|\Lambda_{A_1,q_1}^{\Gamma_+,\Gamma_0}-\Lambda_{A_2,q_2}^{\Gamma_+,\Gamma_0}\|<1$, we have
\begin{align*}
\|dA_1-dA_2\|_{L^2(\Omega)}\leq C \left | \log\left | \log  \|\Lambda_{A_1,q_1}^{\Gamma_+,\Gamma_0}-\Lambda_{A_2,q_2}^{\Gamma_+,\Gamma_0}\|  \right |\right |  ^{-\frac{\varepsilon}{3(\varepsilon+1)}},
\end{align*}
where $\varepsilon\in(0,\frac{1}{2})$.
\end{theorem}

 \begin{theorem}\label{th3}
Let $\Omega\subset\mathbb R^3$ be a bounded ball and let  $\Gamma_+,\Gamma_0,\omega$ be as above.   Then, there exists a constant $C>0$ such that for all $ A_1, A_2 \in  \mathscr{A}(\Omega, M, \omega)$, $q_1,q_2\in \mathscr{Q}(\Omega, M, \omega) $ and $0<\|\Lambda_{A_1,q_1}^{\Gamma_+,\Gamma_0}-\Lambda_{A_2,q_2}^{\Gamma_+,\Gamma_0}\|<1$, we have
\begin{align*}
\|q_1-q_2\|_{L^2(\Omega)}\leq C \left | \log\left | \log\left | \log  \|\Lambda_{A_1,q_1}^{\Gamma_+,\Gamma_0}-\Lambda_{A_2,q_2}^{\Gamma_+,\Gamma_0}\|  \right |\right |\right |  ^{-\frac{\varepsilon}{3(\varepsilon+1)}},
\end{align*}
where $\varepsilon\in(0,\frac{1}{2})$.
\end{theorem} 
\begin{remark}
	The assumption is  a commonly used assumption for inverse coefficient problem (see e.g., \cite{ammari2004reconstruction}, \cite{bellassoued2009logarithmic}, \cite{mbellassoued2009stability}, \cite{bellassoued2008inverse}, \cite{bellassoued2006logarithmic}, \cite{joud2009stability}). The assumption means that in order to determine $A, q$, we need to know it in a neighborhood of the boundary. This is very realistic in most of the applications because in most applications coefficients are already known or easy to be known around the boundary (see e.g., \cite{ammari2004reconstruction}, \cite{bellassoued2009logarithmic}).
\end{remark} 
 
 This paper is organized as follows. In section 2,
 we introduce the attenuated geodesic ray
transform and geodesic coordinates. Section 3 is devoted to constructing CGO solutions to the
magnetic Schr\"odinger equation with support constraint on the boundary by using geodesic coordinates. In Section 4 and Section 5, we
prove Theorem \ref{th1} and Theorem \ref{th2}, \ref{th3}, respectively. Finally, we introduce some properties of the 
 attenuated geodesic ray
transform in the appendix.

\section{Attenuated geodesic ray transform and geodesic coordinates} 
In this section, we briefly introduce the attenuated geodesic ray transform  on a slightly smaller open subset than the upper half hemisphere. To be in line with the coordinates of the attenuated geodesic ray transform, we introduce appropriate coordinates in $\Omega$.
 For more details on this topic, see \cite{caro2016sef}, \cite{potenciano2022stability}.

For $\hbar \in [0,1)$,  define
\[
S^{2}_{>\hbar}= \left\{ x\in S^{2}\, : \, x_3>\hbar\right\}\subset \mathbb{R}^3,
\]
where $S^2:=\{x\in\R^3:|x|=1\}.$
Now consider $0<\beta^\prime<\beta <1$ and $S^{2}_{>\beta^\prime}$ provided with the metric induced by the canonical Euclidean metric. The set of boundary inward-pointing unit vectors to the unit sphere bundle 
 \[
S(S^{2}_{>\beta^\prime}) = \left\{ (y, \eta)\in TS^{2}_{>\beta^\prime}: |\eta|=1\right\}
\]
is given by 
\[
\partial_+ S (S^{2}_{>\beta^\prime})=\left\{ (y, \eta)\in S(S^{2}_{>\beta^\prime}) :  y \in \partial S^{2}_{>\beta^\prime}, \ \left \langle \eta, \nu(y) \right \rangle <0 \right\},
\]
where $\nu$ denotes the outer unit normal vector to $\partial S^{2}_{>\beta^\prime}$. Let $H$ be a complex-valued function defined on $S (S^{2}_{>\beta^\prime})$. The geodesic ray transform with real attenuation $-\lambda<0$ of $H$ at $(y, \eta)\in \partial_+ S(S^{2}_{>\beta^\prime})$ is defined by
\begin{equation}\label{defi_atte_geod_ray_trans}
(T_\lambda H)(y, \eta)= \int_0^{\tau(y, \eta)} e^{-\lambda \theta} H(\gamma_{y, \eta}(\theta), \dot{\gamma}_{y, \eta}(\theta)) \, d\theta,
\end{equation}
where $\tau(y, \eta)$ denotes the first arrival time to $\partial S^{2}_{>\beta^\prime}$ of the unit speed geodesic $\gamma_{y, \eta}$ starting at $y$ with initial velocity $\eta$. The upper dot $\dot{}:= \frac{d}{d\theta}$ represents the derivative of the variable $\theta$.  

There are some
properties of the attenuated geodesic ray transform
  which will be used in the proof of Theorem \ref{th1}, Theorem \ref{th2} and Theorem \ref{th3}.
  For the convenience
  of the readers, we put
   them in appendix.
  
Now we introduce the geodesic coordinates in $\Omega$.

For the rest of this paper,  without loss of generality, we can assume that 
\begin{equation}\label{geodesic_coordinates}
 \quad 0\notin  ch(\overline{\Omega}),\quad \overline{\Omega}\subset \mathbb{R}^3_+:=\left\{ x\in \mathbb{R}\, :\, x_3>0\right\}.
\end{equation}
Here $ch(\overline{\Omega})$ stands for the convex hull of $\overline\Omega$.
We deduce that there exists $T>0$ and $\beta\in (0,1)$ (depending on $\Omega$ and the distance from zero to $\Omega$) such that every $x\in \Omega$ can be written as 
\[
x= e^t w, \qquad \;  t=\log \left| x\right| \in (-T, T), \quad w= \frac{x}{| x|}\in S^{2}_{>\beta}.
\]
Let $0<\beta^\prime<\beta$. We claim that in turn $S^{2}_{>\beta}$ can be parametrized by geodesics on the unit sphere starting on $\partial S^{2}_{>\beta^\prime}$. Indeed, fixing an arbitrary $y\in \partial S^{2}_{>\beta^\prime}$, every $w\in S^{2}_{>\beta}$ may be written as
\[
w = (\cos \theta)y + (\sin \theta) \eta, \quad \theta \in  (\epsilon, \pi-\epsilon),\;  \eta \in y^{\perp}\cap S^{2}_{>0},
\]
%\begin{equation}\label{w_ar_x_p}
%w = (\cos \theta)y + (\sin \theta) \eta, \quad \theta \in  (\epsilon, \pi-\epsilon),\;  \eta \in y^{\perp}\cap S^{n-1}_{>0},
%\end{equation}
for some $\epsilon\in (0, \pi)$ depending on $\beta$ and $\beta^\prime$ but independent of $y$. Here $\theta = d_{S^{2}}(y,w)=\arccos\langle y, w\rangle$ and $\eta= \theta^{-1}\exp_y^{-1}w$. Since $y\in \partial S^{2}_{>\beta^\prime}$, $d_{S^{2}} (y, \, \cdot \,)$ is smooth in $S^{2}_{>\beta}$. In those coordinates, the Lebesgue measure becomes
\[
dx = e^{3t} dt \, dw = e^{3t} \sin\theta \, dt  \,  d\theta \, d \eta,
\]
where $dw$ and $d\eta$ denote the Lebesgue measures on $S^{2}$ and $S^{1}$ provided with the canonical metrics of $\mathbb{R}^3$ and $\mathbb{R}^{2}$, respectively. Thus, $\Omega$ can be imbedded into $\mathbb{R}\times S^{2}_{>\beta}$ or $\mathbb{R}\times \mathbb{R}\times S^{1}$.

\begin{lemma}[{\cite[Lemma 3.1]{potenciano2022stability}}]\label{geo}
Let $\Omega\subset \mathbb{R}^3$ be a bounded open set so that \eqref{geodesic_coordinates} is fulfilled. Let $0<\beta^\prime<\beta<1$ be as above. Fix $y\in \partial S^{2}_{>\beta^\prime}$. 
 Then there exist $T>0$ and $\epsilon\in (0, \pi)$ (both independent of $y$) such that 
\[
\begin{matrix}
\Psi_y:&\Omega  &\rightarrow& (-T, T)\times (\epsilon, \pi-\epsilon)\times y^\perp \cap S^{2}_{>0} \\ 
 &x& \mapsto&(t, \theta, \eta)
\end{matrix}
\]
defines a change of variables, where
\[
\begin{aligned}
&x= e^t\, \gamma_{y, \eta}(\theta),\quad  \gamma_{y, \eta}(\theta) = (\cos \theta)y + (\sin \theta) \eta,\\
 &t=\log\left| x\right|, \quad \theta= d_{S^{2}}(y, \frac{x}{| x|}), \\
& \eta= (d_{S^{2}}(y, \frac{x}{| x|}))^{-1}\exp^{-1}_y(\frac{x}{| x|}).
\end{aligned}
\]
The function $d_{S^{2}} (y, \, \cdot \,)$ is smooth on $S^{2}_{>\beta}$, and the determinant of the Euclidean metric in $\Psi_y(\Omega)$ is 

\begin{equation}\label{det}
|g|:=\det g = e^{6t} (\sin \theta)^{2} \det g_{S^{1}},
\end{equation}
where $g_{S^{1}}$ is the canonical metric on the hypersphere $S^{1}$. 
\end{lemma}
\begin{remark}[{\cite[Remark 3.2]{potenciano2022stability}}]
\label{laplace_beltrami_psi}
Fix $y\in \partial S^{2}_{>\beta^\prime}$. Let $\rho(x):=\log |x|+ {\rm i}  d_{S^{2}}(y, \frac{x}{| x|})$. Set $z:=t+{\rm i}\theta$ and $2\partial_{\overline{z}}:= \partial_t + {\rm i}\partial_\theta$. Writing $\widetilde{f}=f\circ \Psi_y^{-1}$, we get 
\[
\begin{aligned}
&\widetilde{\rho}=z,\quad  (\nabla \rho)^{\widetilde{}}= e^{-2t}(\partial_t+{\rm i} \partial_\theta), \quad (\nabla \rho \cdot \nabla)^{\widetilde{}}= 2e^{-2t}\partial_{\overline{z}}, \\
& \widetilde{\Delta \rho}= 2e^{-2t}\, \partial_{\overline{z}}(\log(|g|^{\frac{1}{2}}e^{-2t})).
\end{aligned}
\]
Note that any magnetic potential $A\in W^{2, \infty}(\overline\Omega; \mathbb{R}^3)$ can be identified with $\sum_{j=1}^3 a_j dx_j$. Thus, $A$ may be written in $\Psi_y$-coordinate as
\[
A= A_t \,dt + A_{\theta} \,d\theta+ A_{\eta} d\eta,
\]
where
\begin{equation}\label{y1}
\begin{aligned}
A_t(t, \theta, \eta)&= e^t\, A(e^t \, \gamma_{y, \eta}(\theta))\cdot \gamma_{y, \eta}(\theta),\\
A_\theta(t, \theta, \eta)&= e^t\, A(e^t \, \gamma_{y, \eta}(\theta))\cdot \dot{\gamma}_{y, \eta}(\theta), \; \dot{\gamma}= d\gamma / d\theta.
\end{aligned}
\end{equation}

\end{remark}

\section{Complex geometric optic solutions}

In this section, we construct CGO solutions in geodesic coordinates to $\mathscr{L}_{A, q}\,u=0$ with support constraint on the boundary by using the methods in \cite{potenciano2022stability} and   
\cite{potenciano2016stability}.

\begin{proposition}\label{cgo2}
Let $A\in C^{2}(\overline\Omega; \mathbb{R}^3)$ and $q\in L^\infty(\Omega; \mathbb{R})$. Assume $\Omega\subset \mathbb{R}^3$ as in \eqref{geodesic_coordinates}. There exists $\tau_0>0$ and $C>0$ (both depending on $\Omega$, $\left\|  A \right\|_{L^\infty(\overline\Omega)}$ and $\left\| q \right\|_{L^\infty(\Omega)}$) such that the equation \begin{align*}
     \begin{cases}
            \mathscr{L}_{A,q}u=0  & \text{ in } \Omega, \\ u|_{\Gamma_+^c} = 0
     \end{cases}
\end{align*}
has a solution $u\in H^1(\Omega)$ of the form
\begin{align}\label{cgo}
u= e^{\tau(\varphi + {\rm i}\psi)}\left( a + r \right)-e^{\tau l}b,
\end{align}
with the following properties: 
\begin{item}
\item[(i)] The functions $\varphi$ and $\psi$ are defined by 
\begin{equation}\label{eikonal}
\varphi(x)=\log |x|, \qquad\quad \psi(x)= d_{S^{2}}(y, \frac{x}{|x|}),
\end{equation}
where $y\in S^{2}_{>\beta^\prime}$ is chosen such that $\psi$ is smooth in $\Omega$. 
\item[(ii)] The complex-valued function $a$ belongs to $W^{1,\infty}(\Omega)$ and satisfies  
\begin{align*}
	\left[ 2D(\varphi + {\rm i}\psi) \cdot D + 2A\cdot D(\varphi + {\rm i}\psi) + D^2(\varphi + {\rm i}\psi) \right]a=0,~ {\rm in}~ \Omega,
\end{align*}
\begin{align*}
\left \| a  \right \|_{W^{\alpha, \infty}(\Omega)} \lesssim \left \| A \right \|_{W^{\alpha,\infty}(\Omega)}, \; \left | \alpha \right |\leq 1.
\end{align*}

\item[(iii)] The function $l$ depends on the a priori bounds of $A$ and $q$, and  satisfies
\begin{align*}
\Re l(x)= \varphi( x) -k(x),	
\end{align*}
where $k(x) \simeq dist (x, \Gamma_+^c)$ in $G$, a neighborhood of $\Gamma_+^c$.

\item[(iv)]  The function $b$ is twice continuously differentiable on $\Omega$ with ${\rm supp} b\subset G$; and it  depends on the a priori bounds of $A$ and $q$.

\item[(v)] Finally, $r\in H^1(\Omega)$ satisfies $r|_{\Gamma_+^c}=0$ and for all $\tau \geq \tau_0$ the following estimates hold true
\begin{align}\label{c3}
 \left \|\partial^{\alpha} r  \right \|_{L^2(\Omega)} \leq C \tau ^{ \left | \alpha \right |-1} &, \left |\alpha  \right |	\leq 1.
\end{align}
\end{item}
Moreover, we have 
\begin{equation}\label{c1}
\left \| l  \right \|_{H^1(\Omega)} \leq C, \quad \left \|\nabla l  \right \|_{L^\infty(\Omega)}\leq C
\end{equation}
and
\begin{equation}\label{c2}
\left \|e^{-\tau k}  \right \|_{L^2(\Omega)} \leq C\tau^{-\frac{1}{2}}, \quad  \left \| b  \right \|_{H^1(\Omega)} \leq C.
\end{equation}
\end{proposition}

\begin{proof}
	
	We are looking for solutions of the form 
\[
u= e^{\tau\rho}\left(  a+ r \right)-e^{\tau l}b,\quad \rho= \varphi + {\rm i}\psi,
\]
where $(\varphi,\psi)$ given by (\ref{eikonal}) is a solution of the eikonal equation (\cite{sjostrand2007calderon})  
$$\left| \nabla \varphi \right| = \left| \nabla \psi\right|,\quad \nabla \varphi \cdot \nabla\psi =0, \quad \mbox{in}\; \Omega,
$$
which leads to 
$$D\rho\cdot D\rho=0.$$
 A straightforward computation shows
\begin{align}\label{p1}
0=&\tau^{-2}	e^{-\tau\rho}\mathscr L_{A,q}u\nonumber\\
=&\tau^{-2}	e^{-\tau\rho}\left[\mathscr L_{A,q}\left(e^{\tau\rho}\left( a + r  \right)\right)-\mathscr L_{A,q}\left(e^{\tau l}b\right)\right]\nonumber\\
\begin{split}
	=&\tau^{-2}\mathscr L_{A,q}a+\tau^{-1}\left(2D\rho\cdot Da+2A\cdot D\rho a+D^2\rho a\right)+\tau^{-2}	e^{-\tau\rho}\mathscr L_{A,q}\left(e^{\tau\rho}r\right)\\
	&-e^{-\tau\rho}e^{\tau l}\left[\tau^{-2}\mathscr L_{A,q}b+Dl\cdot Dlb+\tau^{-1}\left(2Dl\cdot Db+2Dl\cdot Ab+D^2l
	b\right)\right].
\end{split}
\end{align}

This naturally suggests the following construction.

\noindent {\bf{Equation for $a$}}. 
 In order to reduce the right-hand side of (\ref{p1}),
we start by despising the first term of $\tau^{-1}$
 order. We consider $a$ satisfying in $\Omega$
 \begin{align}\label{p2}
\left(  2D\rho \cdot D + 2A\cdot D\rho + D^2\rho \right) a=0.
 \end{align}
Similar to the proof of
{\cite[Proposition 3.4]{potenciano2022stability}},
we will solve (\ref{p2}) with the help of the $\Psi_y$-coordinates introduced in Section 3. Fix $y\in \partial S^{2}_{>\beta^\prime}$ and consider the $\Psi_y$-coordinates described in Lemma \ref{geo}. Taking into account Remark \ref{laplace_beltrami_psi}, (\ref{p2}) becomes a $\partial_{\overline{z}}$-equation for $\widetilde{a}:=a\circ\Psi^{-1}_y$ and reads in $\Psi_y(\Omega)$:
\begin{equation}\label{p3}
\left[\partial_{\overline{z}}+ \partial_{\overline{z}}\left(\log(e^{-t} |g|^\frac{1}{4}) \right)+\frac{{\rm i}}{2}(A_t+{\rm i}A_\theta)\right]\widetilde{a} =0.
\end{equation}
Multiplying both sides by $e^{-t}|g|^\frac{1}{4}$, we deduce that
\begin{equation}\label{p4}
\widetilde{a}= |g|^{-\frac{1}{4}} e^t e^{\Phi}=  |g_{S^{1}}|^{-\frac{1}{4}}\, e^{-\frac{t}{2}}(\sin\theta)^{-\frac{1}{2}}e^{\Phi}
\end{equation}
 is a solution to (\ref{p3})  and for any fixed $\eta\in y^\perp\cap S^{2}$,
\begin{equation}\label{p5}
(\partial_{\overline{z}}\, \Phi)(\cdot, \eta) +\frac{{\rm i}}{2}(A_t +{\rm i}A_\theta)(\cdot, \eta)=0, \quad \mbox{in}\; \Psi_y(\Omega).
\end{equation}
As shown in \cite{potenciano2022stability}, for every $|\alpha|\leq 1$:
\begin{equation}\label{p6}
\left\| \partial^\alpha\Phi \right\|_{L^\infty(\Psi_y(\Omega))} \leq C \left\| \partial^\alpha( A\circ \Psi_y) \right\|_{L^\infty(\Psi_y(\Omega))} \leq C \left\| \partial^\alpha A\right\|_{L^\infty(\Psi_y(\Omega))},
\end{equation}
 Hence, $a=\widetilde{a}\circ \Psi_y\in W^{2, \infty}(\Omega)$ solves (\ref{p2}). Finally, combining (\ref{p4}) and (\ref{p6}), we get
\begin{equation}\label{p7}
\left\| a\right\|_{W^{\alpha,\infty}(\Omega)}\leq C\left\| \widetilde{a}\right\|_{W^{\alpha,\infty}(\Psi_y(\Omega))}\leq C \left\| A\right\|_{W^{\alpha,\infty}(\Psi_y(\Omega))},\quad|\alpha|\leq 1.
\end{equation}

By (\ref{p1}) and (\ref{p2}), we deduce that 
$R:=e^{{\rm i}\tau\psi}r$ has to satisfy 
\begin{align}\label{p8}
\mathscr L_{A,q,\varphi}R :=&\tau^{-2}e^{-\tau\varphi}\mathscr L_{A,q}\left(e^{\tau\varphi}R\right)\nonumber\\
\begin{split}
=&	-\tau^{-2}e^{{\rm i}\tau \psi}\mathscr L_{A,q}a\\
&+
e^{-\tau\varphi}e^{\tau l}\left[\tau^{-2}\mathscr L_{A,q}b+Dl\cdot Dlb+\tau^{-1}\left(2Dl\cdot Db+2Dl\cdot Ab+D^2l
	b\right)\right],
	\end{split}
\end{align}
where $\mathscr L_{A,q,\varphi}R=\tau^{-2}e^{-\tau\varphi}\mathscr L_{A,q}\left(e^{\tau\varphi}R\right)$.
This equation for $R$ with $R|_{\Gamma_+^c}=0$ can be solved by using \cite[Proposition 9.1]{chung2014partial}. Since we would like to have $u|_{\Gamma_+^c}=0$, from (\ref{cgo}) we deduce that 
$$(e^{\tau(\varphi + {\rm i}\psi)}a)|_{\Gamma_+^c} =(e^{\tau l}b)|_{\Gamma_+^c}.$$
One way to achieve this condition is considering the functions $l$ and $b$ with the boundary conditions: $l|_{\Gamma_+^c} =(\varphi + {\rm i}\psi)|_{\Gamma_+^c}$ and $ a|_{\Gamma_+^c} =b|_{\Gamma_+^c}$. Moreover, in order to have a decay of $R$ in $\tau$, we have to ensure the decay in $\tau$ of the right-hand side of (\ref{p8}). It can be done by assuming that $Dl\cdot Dl$ and $2Dl\cdot Db+2Dl\cdot Ab+D^2l
	b$ are small enough in a suitable sense.

\noindent {\bf{Equation for $l$}}. 
We claim that for every $p\in\mathbb N$ there exists a function $l$ satisfying
\begin{align}\label{p9}
	\begin{cases}
            Dl\cdot Dl=\mathcal O(dist(x,\Gamma_+^c)^{2p}),\\
         l|_{\Gamma_+^c}=(\varphi + {\rm i}\psi)|_{\Gamma_+^c},\\
         (\partial_\nu l)|_{\Gamma_+^c}=(-\partial_\nu\varphi - {\rm i}\partial_\nu\psi)|_{\Gamma_+^c} .
     \end{cases}
\end{align}

Indeed, first note that the function $\varphi + {\rm i}\psi$ satisfies the first two conditions of (\ref{p9}). The reason to consider the third boundary condition is to avoid the repetition of this solution.  We start by picking coordinates $(t, s)$ in a neighborhood of $\Gamma_+^c$,
where $t$ is the coordinate over $\Gamma_+^c$ and $s$ is perpendicular to $\Gamma_+^c$ and then
stands for $dist(x, \Gamma_+^c)$. Formally, we consider $\widetilde l
$ as follows
$$	\widetilde l(t, s)=\sum_{j=0}^\infty f_j(t)s^j,$$
where the smooth functions $f_j$ can be determined by imposing 	
\begin{align*}
	\begin{cases}
            \nabla\widetilde l\cdot \nabla\widetilde l=0,\\
        \widetilde  l|_{\Gamma_+^c}=(\varphi + {\rm i}\psi)|_{\Gamma_+^c},\\
         (\partial_\nu \widetilde l)|_{\Gamma_+^c}=(-\partial_\nu\varphi - {\rm i}\partial_\nu\psi)|_{\Gamma_+^c} .
     \end{cases}
\end{align*}	
From the boundary conditions, it follows immediately that
\begin{align}\label{p10}
	f_0(t)=(\varphi + {\rm i}\psi)|_{\Gamma_+^c},\quad  f_1(t)=(\partial_\nu\varphi+  {\rm i}\partial_\nu\psi)|_{\Gamma_+^c}.
\end{align}	
By a recursive relation, we can determine $f_j$ for $j\geq 2$. In $(t,s)$-coordinates, the gradient of $\widetilde l$ has the form 
$$
\nabla\widetilde l =\left(\sum_{j=0}^\infty\nabla_tf_j(t)s^j,\sum_{j=0}^\infty f_j(t)js^{j-1}\right).
$$
Thus 
$$
0=\nabla\widetilde l \cdot \nabla\widetilde l=\sum_{m=0}^\infty \left( \sum_{j+k=m} \left(\nabla_tf_j\cdot \nabla_tf_k+(j+1)(k+1)f_{j+1}f_{k+1}\right)\right)s^m,$$
which implies that
\begin{align}\label{p11}
	\sum_{j+k=m}\left( \nabla_tf_j\cdot \nabla_tf_k+(j+1)(k+1)f_{j+1}f_{k+1}\right)=0,\quad m\in \mathbb N.
\end{align}
From this recursive formula, we have for $m\geq 1$
$$(m+1)f_1f_{m+1}=	-\sum_{j+k=m}\nabla_tf_j\cdot \nabla_tf_k-\sum_{j+k=m\atop j\neq 0}(j+1)(k+1)f_{j+1}f_{k+1}.$$
Thus, to determine $f_{m+1}$ we need to verify that $f_1\neq 0$ on $\Gamma_+^c$. On the one hand, $\partial_\nu\varphi=\frac{\nu\cdot x}{|x|^2}<0$ on $\Gamma_+^c$, since $\Gamma_+^c\subset \partial\Omega_-$. On the other hand,  $\Gamma_+^c$ is a compact subset of the boundary, thus taking into account (\ref{p10}), we deduce that $|f_1|>\epsilon_0>0$. Hence, we can divide by $f_1$ the last above recursive identity to know $f_m$ for all $m\in\mathbb N$. From here, it is immediate to see that the $p$-truncation of the serie corresponding to $\widetilde l$ gives us a solution of (\ref{p9}). Indeed, consider the $p$-truncation of $\widetilde l$  defined by 
\begin{align}\label{p13}
	l_p(t,s)=\sum_{j=0}^p f_j(t)s^j.
\end{align}
By (\ref{p11}) and a straightforward condition computation, we obtain 
\begin{align*}
	\nabla l_p\cdot\nabla l_p&=\sum_{m=0}^{2(p-1)}\left(\sum_{j+k=m} \nabla_tf_j\cdot \nabla_tf_k+(j+1)(k+1)f_{j+1}f_{k+1}\right)s^m+\mathcal O(s^{2p})\\
	&=\mathcal O(s^{2p}).
\end{align*}	
Moreover, by (\ref{p10}) we deduce that $ l_p|_{\Gamma_+^c}=l_p(t,0)=	(\varphi + {\rm i}\psi)|_{\Gamma_+^c}$ and $(\partial_\nu l_p)|_{\Gamma_+^c}=-\partial_s l_p(t,0)=(-\partial_\nu\varphi - {\rm i}\partial_\nu\psi)|_{\Gamma_+^c}$; so $l_p$ satisfies (\ref{p9}). Thus, one gets 
\begin{align*}
	l_p(t,s)&=f_0(t)+s\left(f_1(t)+\sum_{j=0}^{p-1} f_{j+1}(t)s^j\right)\\
	&=(\varphi + {\rm i}\psi)|_{\Gamma_+^c}+s \left((\partial_\nu\varphi +{\rm i}\partial_\nu\psi)|_{\Gamma_+^c}+\sum_{j=0}^{p-1} f_{j+1}(t)s^j\right).
\end{align*}
	Hence, we have 
	$$\Re l_p=\varphi|_{\Gamma_+^c}+s \left(\partial_\nu\varphi|_{\Gamma_+^c}+\sum_{j=0}^{p-1} \Re f_{j+1}(t)s^j\right).$$
	Taking $s$ small enough and since 
$\partial_\nu\varphi |_{\Gamma_+^c}=\frac{\nu\cdot x}{|x|^2}|_{\Gamma_+^c}<-\epsilon_0<0$, we conclude that 	$\Re l_p=\varphi(x)-k(x)$ with $0<s\rho_0\leq k(x)\leq s\rho_1$ in a neighborhood of $\Gamma_+^c$. Here $\Re Z$ denotes the real part of the function $Z$. Thus, we conclude that $l=l_p$ satisfies (\ref{p9}). Then, (\ref{c1}) is satisfied. In addition, we have
\begin{align*}
	\left \|e^{-\tau k}  \right \|^2_{L^2(\Omega)}&=\int_{\{x\in \Omega,dist(x,\Gamma_+^c)\leq \tau^{-\frac{1}{2}}\}} e^{-2\tau k(x)}\,dx+\int_{\{x\in \Omega,dist(x,\Gamma_+^c)>\tau^{-\frac{1}{2}}\}} e^{-2\tau k(x)}\,dx\\
	&\leq\int_{\{x\in \Omega,dist(x,\Gamma_+^c)\leq \tau^{-\frac{1}{2}}\}} 1\,dx+\int_{\{x\in \Omega,dist(x,\Gamma_+^c)>\tau^{-\frac{1}{2}}\}} e^{-C\tau^{\frac{1}{2}}}\,dx\\
	&\leq C\tau^{-1},
\end{align*}
which proves the first inequality of (\ref{c2}).
	
\noindent {\bf{Equation for $b$}}. 
Once proved the existence of the function $l$, we consider $b$ being a solution of the equation 
\begin{align}\label{p12}
	\begin{cases}
           2Dl\cdot Db+(2Dl\cdot A+D^2l)b=\mathcal O(dist(x,\Gamma_+^c)^{2})\quad {\rm in}~\Omega,\\
         b|_{\Gamma_+^c}=a|_{\Gamma_+^c}.
     \end{cases}
\end{align}
We try a solution of the form 
\begin{align}\label{p16}
	b(t,s)=b_0(t)+b_1(t)s+b_2(t)s^2,
\end{align}
where the functions $b_j$ will be determined later on. By boundary condition, we
immediately deduce that $b_0(t) =a|_{\Gamma_+^c}$. It remains to determine $b_1$ and $b_2$. At
this point, there is a slight difference with respect to the construction of $l$. This is
because the magnetic potential $A$ has only integer derivative until the second order,
so its Taylor series is not well-defined. For this reason, we consider its residual
approximation until the second order in the $(t, s)$-coordinates as follows
$$A(t,s)=\left(A_0'(t)+A_1'(t)s+R_{A}'(t,s),A_0^n(t)+A_1^n(t)s+R_{A}^n(t,s)\right),$$
where $A_j'$ and $R_{A}'$ are vector-valued functions in $\mathbb R^2$, 
$A_j^n$ and $R_{A}^n$ are real-valued functions with $j=0,1$. Since $A\in C^2(\overline\Omega)$, we deduce that 
$$(A_0',A_0^n)\in C^2(\overline\Omega),\quad (A_1',A_1^n)\in C^1(\overline\Omega),\quad (R_{A}',R_{A}^n) \in C(\overline\Omega).$$
Moreover, by residual approximation, we have 
\begin{align}\label{p14}
	\|(R_{A}'(t,s),R_{A}^n(t,s))\|\leq Cs^2,
\end{align}
where the constant $C>0$ only depends on $\Omega$ and $\|A\|_{C^2(\overline\Omega)}$. Now, for a fixed $p\in \mathbb N$, we consider $l=l_p$ defined by (\ref{p13}). Thus, by an easy computation, we obtain
\begin{align}\label{p15}
	       2Dl\cdot Db+(2Dl\cdot A+D^2l)b=d_0(t,s)+d_1(t,s)s+\mathcal O(s^2),
\end{align}
where we have used (\ref{p14}) to get the term $
\mathcal O(s^2)$. Here, the function $d_0$ and $d_1$ are defined by 
\begin{align}\label{p17}
	\begin{split}
		d_0(t,s)=-2(\nabla_tf_0\cdot \nabla_tb_0+f_1b_1)-[2{\rm i}(\nabla_tf_0\cdot A_0'+f_1A_0^n)+\Delta_tf_0+2f_2]b_0
	\end{split}
\end{align}
and
\begin{align}\label{p18}
	\begin{split}
		d_1(t,s)=&-2(\nabla_tf_0\cdot \nabla_tb_1+\nabla_tf_1\cdot \nabla_tb_0+2f_1b_2+2f_2b_1)\\
		&-2{\rm i}[\nabla_tf_0\cdot A_0'+f_1A_0^n+\Delta_tf_0+2f_2]b_1\\
		&-[2{\rm i}(\nabla_tf_0\cdot A_1'+\nabla_tf_1\cdot A_0'+f_1A_1^n+2f_2A_0^n)+\Delta_tf_1]b_0.
	\end{split}
\end{align}
According to (\ref{p15}), the function $b$ defined by (\ref{p16}) satisfies (\ref{p12}) whenever $d_0=d_1=0$. In this way, since $|f_1|>\epsilon_0>0$ on $\Gamma_+^c$, we can divide by $f_1$ both sides of (\ref{p17}) to obtain $b_1\in C^2(\Omega)$. Once known $b_1$, we divide by $a_1$ now both sides of (\ref{p18}) to obtain $b_2\in C^1(\Omega)$.

\noindent {\bf{Equation for $r$}}.
Finally, we prove the existence of $r\in H^1(\Omega)$. We claim that $v$ defined by 
\begin{align*}
	\begin{split}
		v=-\tau^{-2}e^{{\rm i}\tau \psi}\mathscr L_{A,q}a+
e^{-\tau\varphi}e^{\tau l}\left[\tau^{-2}\mathscr L_{A,q}b+Dl\cdot Dlb+\tau^{-1}\left(2Dl\cdot Db+2Dl\cdot Ab+D^2l
	b\right)\right],
	\end{split}
\end{align*}
belongs to $L^2(\Omega)$. More precisely, $\|v\|_{L^2(\Omega)}=\mathcal O(\tau^{-2})$. Indeed, we divide the analysis in two cases.

\noindent {\bf{First case}}.	
When $dist(x,\Gamma_+^c)\leq \tau^{-\frac{1}{2}}$. In this case, we consider (\ref{p9}) with 	$p=2$ to obtain 
$$|Dl\cdot Dl|\leq Cs^4\leq C\tau^{-2}.$$
Therefore, by (\ref{p12}) we also obtain 
$$|2Dl\cdot Db+(2Dl\cdot A+D^2l)b|\leq C s^2\leq C\tau^{-1}.$$
Since $|e^{-\tau\varphi}e^{\tau l}|=e^{-\tau k}\leq 1$, we deduce that $|v(x)|\leq	C\tau^{-2}$.

\noindent {\bf{Second case}}.	
When $dist(x,\Gamma_+^c)> \tau^{-\frac{1}{2}}$. In this case, we 
consider (\ref{p9}) with 	$p=1$ to obtain 
$$|Dl\cdot Dl|\leq Cs^2.$$
Analogously to the previous case, we also have 
$$|2Dl\cdot Db+(2Dl\cdot A+D^2l)b|\leq C s^2.$$
On the one hand, since $k(x)\simeq s(x)=dist(x,\Gamma_+^c)$ and $s>\tau^{-\frac{1}{2}}$, we have 
\begin{align*}
&\left|e^{-\tau\varphi}e^{\tau l}\left[\tau^{-2}\mathscr L_{A,q}b+Dl\cdot Dlb+\tau^{-1}\left(2Dl\cdot Db+2Dl\cdot Ab+D^2l
	b\right)\right]	\right|\\
\leq &Ce^{-\tau k}	(\tau^{-2}+s^2+\tau^{-1}s^2)\leq C(\tau s)^{-2}(\tau^{-2}+s^2+\tau^{-1}s^2)\leq C\tau^{-2}.
\end{align*}
On the other hand, 	
	we have
$$\left|\tau^{-2}e^{{\rm i}\tau \psi}\mathscr L_{A,q}a\right|\leq C\tau^{-2}.$$
Combining these inequalities, we deduce that $|v(x)|\leq	C\tau^{-2}$. This proves the claim.

 Hence, according to \cite[Proposition 9.1]{chung2014partial}, there exists $R\in H^1(\Omega)$ satisfying 
	$\mathscr L_{A,q,\varphi}R =v, R|_{\Gamma_+^c}=0$ and the following estimate
	$$\|R\|_{H^1(\Omega)}\leq C\tau\|v\|_{L^2(\Omega)}\leq C\tau^{-1}.$$
	It is a simple matter to verify that $r=e^{-{\rm i}\tau\psi}R$
belongs to $H^1(\Omega)$ and satisfies (\ref{c3}). This completes the proof of Proposition \ref{cgo2}.
\end{proof}
 
If the boundary condition is not needed, then the result is as follows:

\begin{proposition}[{\cite[Proposition 3.4]{potenciano2022stability}}]\label{cgo1}
Let $A\in C^{2}(\overline\Omega; \mathbb{R}^3)$ and $q\in L^\infty(\Omega; \mathbb{R})$. Assume $\Omega\subset \mathbb{R}^3$ as in \eqref{geodesic_coordinates}. There exists $\tau_0>0$ and $C>0$ (both depending on  $\Omega$, $\left\|  A \right\|_{L^\infty(\overline\Omega)}$ and $\left\| q \right\|_{L^\infty(\Omega)}$) such that the equation  $$\mathscr{L}_{A , q} u=0 \quad {\rm in} ~\Omega$$ has a solution $u\in H^1(\Omega)$ of the form
\[
u= e^{\tau(-\varphi + {\rm i}\psi)}\left( a + r  \right),\quad \tau \geq \tau_0,
\]
with the properties:
\begin{item}
\item[(i)] The functions $\varphi$ and $\psi$ are defined by 
$$
\varphi(x)=\log |x|, \qquad\quad \psi(x)= d_{S^{2}}(y, \frac{x}{| x|}),
$$
where $y\in S^{2}_{>\beta^\prime}$ is chosen such that $\psi$ is smooth in $\Omega$. 
\item[(ii)] The complex-valued function $a$ belongs to $W^{1,\infty}(\Omega)$ and satisfies  
\begin{align*}
\left[ 2D(-\varphi + {\rm i}\psi) \cdot D + 2A\cdot D(-\varphi + {\rm i}\psi) + D^2(-\varphi + {\rm i}\psi) \right]a=0,~ {\rm in}~ \Omega,	
\end{align*}
\begin{align*}
\left \| a \right \|_{W^{\alpha, \infty}(\Omega)} \leq C \left \| A \right \|_{W^{\alpha,\infty}(\Omega)}, \; \left | \alpha \right |\leq 1.
\end{align*}
In addition, the function  $a$ has the following form in $\Psi_y$-coordinates 
\begin{align*}
	\widetilde{a}:=a\circ\Psi^{-1}_y=  |g_{S^{1}}|^{-\frac{1}{4}}\, e^{-\frac{t}{2}}(\sin\theta)^{-\frac{1}{2}}e^{\Phi}a_0,
\end{align*}
for any arbitrary and fixed $y\in \partial S^{2}_{>\beta^\prime}$ with $\partial_{\overline{z}}\overline a_0=0$ and 
\begin{align*}
(\partial_{\overline{z}}\, \overline
\Phi)(\cdot, \eta) -\frac{{\rm i}}{2}(A_t +{\rm i}A_\theta)(\cdot, \eta)=0 \quad \mbox{in}\; \Psi_y(\Omega).
\end{align*}
For every $|\alpha|\leq 1$:
\begin{align*}
	\left\| \partial^\alpha\Phi \right\|_{L^\infty(\Psi_y(\Omega))} \leq C \left\| \partial^\alpha A\right\|_{L^\infty(\Psi_y(\Omega))},
\end{align*}
and 
\begin{align*}
\| a\|_{H^1(\Omega)}\leq C\| a_0\|_{H^1(\Psi_y(\Omega))}.
\end{align*}
\item[(iii)] The  function $r$ belongs to $H^1(\Omega)$ and satisfies the estimate for all $\tau\geq \tau_0$
\begin{align*}
 \left \|\partial^{\alpha} r  \right \|_{L^2(\Omega)} \leq C \tau ^{ \left | \alpha \right |-1} \left \|  a\right \|_{H^1(\Omega)},\; \left |\alpha  \right |	\leq 1.
\end{align*}
\end{item}
\end{proposition}

\section{Proof of Theorem \ref{th1}}

The main purpose of this section is to prove Theorem \ref{th1}. Let $\Omega\subset \mathbb{R}^3$ be a bounded domain so that \eqref{geodesic_coordinates} is fulfilled. We recall the
definition of the DtN map $\Lambda_{A,q}^{\Gamma_+,\Gamma_0}$:
\begin{align}\label{map1}
\begin{split}
\Lambda_{A,q}^{\Gamma_+,\Gamma_0}: H_{\Gamma_+}^{\frac{1}{2}}(\partial \Omega)&\rightarrow H^{-\frac{1}{2}}(\Gamma_0)\\
 f &\mapsto (\partial_\nu + {\rm i}A\cdot \nu)u|_{\Gamma_0},
 \end{split}
\end{align}
the set $H^{\frac{1}{2}}_{\Gamma_+}(\partial\Omega)$ denotes the space consisting of all $f\in H^{\frac{1}{2}}(\partial\Omega)$ such that ${\rm supp}f\subset \Gamma_+$.
For simplicity in notation, we abbreviate
$\Lambda_{A,q_1}^{\Gamma_+,\Gamma_0}-\Lambda_{A,q_2}^{\Gamma_+,\Gamma_0}$ as  $\Lambda_{q_1}-\Lambda_{q_2}$.

By Proposition \ref{cgo1}, there  exists $u_1\in H^1(\Omega)$ satisfying
$$\mathscr L_{A,q_1}u_1=0\quad {\rm in}~\Omega,$$
of the form 
\begin{align}\label{b9}
	u_1=e^{\tau(-\varphi+{\rm i}\psi)}(a_1+r_1)
\end{align}
with $a_1,r_1$ satisfying \begin{align}\label{b3}
\| a_1\|_{L^2(\Omega)}\leq C\| a_0\|_{H^1(\Psi_y(\Omega))}\quad{\rm and}\quad \| r_1   \|_{L^2(\Omega)} \leq C\tau^{-1} \| a_0\|_{H^1(\Psi_y(\Omega))}.
\end{align}
In addition, the function  $a_1$ has the following form in $\Psi_y$-coordinates 
\begin{align}\label{a1}
	\widetilde{a}_1:=a_1\circ\Psi^{-1}_y=  |g_{S^1}|^{-\frac{1}{4}}\, e^{-\frac{t}{2}}(\sin\theta)^{-\frac{1}{2}}e^{\Phi_1}a_0,
\end{align}
for any arbitrary and fixed $y\in \partial S^{2}_{>\beta^\prime}$ with $\partial_{\overline{z}}\overline a_0=0$ and 
\begin{align}\label{a2}
(\partial_{\overline{z}}\, \overline
\Phi_1)(\cdot, \eta) -\frac{{\rm i}}{2}(A_t +{\rm i}A_\theta)(\cdot, \eta)=0 \quad \mbox{in}\; \Psi_y(\Omega).
\end{align}

By Proposition \ref{cgo2}, there  exists $u_2\in H^1(\Omega)$ satisfying
\begin{align*}
     \begin{cases}
            \mathscr{L}_{A,q_2}u_2=0  & \text{ in } \Omega, \\ u_2|_{\Gamma_+^c} = 0,
     \end{cases}
\end{align*}
of the form 
\begin{align}\label{htdu}
	u_2= e^{\tau(\varphi + {\rm i}\psi)}\left( a_2 + r_2  \right)-e^{\tau l}b
\end{align}
with $a_2,r_2,l,b$ satisfying \begin{align}\label{b4}
\begin{split}
\left \| a_2  \right \|_{W^{\alpha, \infty}(\Omega)} \leq 
C,\quad \left \|\partial^{\alpha} r_2  \right \|_{L^2(\Omega)} \leq C \tau ^{ \left | \alpha \right |-1} ,\quad \left |\alpha  \right |	\leq 1,\\
\left \| l  \right \|_{H^1(\Omega)} \leq C, \quad \left \|\nabla l  \right \|_{L^\infty(\Omega)}\leq C,\quad\left \|e^{-\tau k}  \right \|_{L^2(\Omega)} \leq C\tau^{-\frac{1}{2}}, \quad  \left \| b  \right \|_{H^1(\Omega)} \leq C. 
\end{split}
\end{align}
In addition, the function  $a_2$ has the following form in $\Psi_y$-coordinates
	\begin{equation}\label{a3}
\widetilde{a}_2:=a_2\circ\Psi^{-1}_y=   |g_{S^1}|^{-\frac{1}{4}}\, e^{-\frac{t}{2}}(\sin\theta)^{-\frac{1}{2}}e^{\Phi_2}
\end{equation}
 for any arbitrary and fixed $y\in \partial S^{2}_{>\beta^\prime}$ and
\begin{equation}\label{b10}(\partial_{\overline{z}}\, \Phi_2)(\cdot, \eta) +\frac{{\rm i}}{2}(A_t +{\rm i}A_\theta)(\cdot, \eta)=0 \quad \mbox{in}\; \Psi_y(\Omega).
\end{equation}
	
Let $v\in H^1(\Omega)$ be the solution to the following problem
\begin{align*}
     \begin{cases}
            \mathscr{L}_{A,q_1}v=0  & {\rm in}~ \Omega, \\ v = u_2 &{\rm on}~\partial\Omega.
     \end{cases}
\end{align*}
Then, by defining $u=v- u_2\in H^1(\Omega)$, we get
\begin{align}\label{b1}
	 \begin{cases}
            \mathscr{L}_{A,q_1}u=(q_2-q_1)u_2  & {\rm in}~ \Omega, \\ u = 0 &{\rm on}~\partial\Omega.
     \end{cases}
\end{align}
Since $q_1, q_2\in L^{\infty}(\Omega)$ and $ u_2\in H^1(\Omega), u\in H^1(\Omega)$, we can see that $u\in H^2(\Omega)$ by the theory of elliptic equations.
Let $\omega\subset\Omega$ be an arbitrary neighborhood of $\partial\Omega$.
We consider three open subsets $\vartheta_j (j=1,2,3)$ of $\omega$, which are also neighborhoods of $\partial\Omega$ with $C^{\infty}$ boundaries,  such that
$$ \overline{\vartheta}_3\backslash\partial\Omega \subset \vartheta_2 , \quad\overline{\vartheta}_2\backslash\partial\Omega\subset \vartheta_1,\quad  \overline{\vartheta}_1\backslash\partial\Omega\subset \omega,$$
and
$$\partial\Omega\subset \partial\vartheta_j, \quad  j=1,2,3.$$ 
To proceed, we introduce a cut-off function $\chi\in C_0^\infty(\Omega)$ satisfying $0\leq\chi\leq1$ and
\begin{align*}
	\chi(x)=
	\begin{cases}
		0,\quad x\in\vartheta_3\\
		1,\quad x\in  \Omega\backslash\vartheta_2.
	\end{cases}
\end{align*}
Thus, if we put $\widetilde u=\chi u$, we see that $\widetilde u$ is a solution of the following problem
\begin{align}\label{b17}
	 \begin{cases}
            \mathscr{L}_{A,q_1}\widetilde u=P(x,D)u+(q_2-q_1)u_2  & {\rm in}~ \Omega, \\\widetilde  u=\partial_\nu\widetilde  u = 0 &{\rm on}~\partial\Omega,
     \end{cases}
\end{align}
where $P(x,D)$ is a first order operator supported in $\vartheta_2\backslash\vartheta_3$ given by 
\begin{align}\label{b2}
	P(x,D)=-\Delta\chi u -2\nabla\chi\cdot\nabla u -2{\rm i}A\cdot\nabla\chi u.
\end{align}	
Multiplying the first equation of (\ref{b17}) by $\overline u_1$ and integrating by parts over $\Omega$, we obtain
\begin{align}\label{b8}
\int_\Omega P(x,D)u\overline u_1\,dx
+\int_ \Omega (q_1-q_2)u_2\overline u_1\,dx=0,
\end{align}
where we have used  $\mathscr{L}_{A,q_1}u_1=0$ in $\Omega$ and $\widetilde  u=\partial_\nu\widetilde  u = 0$ on $\partial\Omega$.

\begin{lemma}\label{lee1}
	Let $P(x,D)$ be the operator from (\ref{b2}) and  let $u,u_1$ be defined as above. There exist constants $c_4,c_5>0$ such that 
	\begin{align*}
	\left|\int_\Omega P(x,D)u\overline u_1\,dx\right|	\leq C\left(e^{-c_4\tau}+e^{c_5\tau}\|\Lambda_{q_1}-\Lambda_{q_2}\|^\frac{1}{2}\right)\| a_0\|_{H^1(\Psi_y(\Omega))},
\end{align*}
	for all $\tau \geq \tau_0$ and 	  $\partial_{\overline{z}}\overline a_0=0$.
\end{lemma}
\begin{proof}
Noting that $P(x,D)$ is  supported in $\vartheta_2\backslash\vartheta_3$ 
and  $u$ is the solution of 
(\ref{b1}) with $q_1-q_2=0$ in $\omega$, we deduce from  \cite[Proposition 2.4]{joud2009stability} that for any $\sigma\geq \sigma_0>0$,
\begin{align}\label{b5}
\left|\int_\Omega P(x,D)u\overline u_1\,dx\right|	\leq & C\|P(x,D)u\|_{L^2(\Omega)}\|u_1\|_{L^2(\Omega)}\nonumber\\
\leq &C\|u\|_{H^1(\vartheta_2\backslash\vartheta_3)}\|u_1\|_{L^2(\Omega)}\nonumber\\
\leq &C\left(e^{-c_1\sigma}\|u\|_{H^1(\Omega)}+e^{c_2\sigma}\|u\|_{H^2(\Omega)}^\frac{1}{2}\|\partial_\nu u\|_{H^{-\frac{1}{2}}(\Gamma_0)}^\frac{1}{2}\right)\|u_1\|_{L^2(\Omega)},
\end{align}
where $c_1,c_2>0$.
Since $u=v-u_2$, $v|_{\partial\Omega}=u_2|_{\partial\Omega}$, we have 
\begin{align}\label{b6}
	\|\partial_\nu u\|_{H^{-\frac{1}{2}}(\Gamma_0)}&=\|\left(\Lambda_{q_1}-\Lambda_{q_2}\right)u_2\|_{H^{-\frac{1}{2}}(\Gamma_0)}\leq C \|\Lambda_{q_1}-\Lambda_{q_2}\|\|u_2\|_{H^{\frac{1}{2}}_{\Gamma_+}(\partial\Omega)}\nonumber\\
	&\leq C \|\Lambda_{q_1}-\Lambda_{q_2}\|\|u_2\|_{H^1(\Omega)},
\end{align}
where we have used the mapping properties of the partial DtN map (\ref{map1}) and  the trace theorem.
Thanks to (\ref{b1}) and using the fact that 0 is not an eigenvalue of the operator $\mathscr{L}_{A,q_1}$, it is easy to see that 
\begin{align}
	\|u\|_{H^1(\Omega)}\leq C\|u_2\|_{L^2(\Omega)}.
\end{align}
Since $\Delta u\in L^2(\Omega)$ and $u\in H_0^1(\Omega)$, by the elliptic regularity and (\ref{b1}), we obtain 
\begin{align}
	\|u\|_{H^2(\Omega)}&\leq C\left(\|\Delta u\|_{L^2(\Omega)}+\|u\|_{L^2(\Omega)}\right)\nonumber\\
	&\leq C\left(\|\mathscr{L}_{A,q_1} u\|_{L^2(\Omega)}+\|u\|_{H^1(\Omega)}\right)\nonumber\\
	&\leq C\|u_2\|_{L^2(\Omega)}.
\end{align}
By (\ref{b3}), one can easily  show that 
\begin{align}
	\|u_1\|_{L^2(\Omega)}=\||\cdot|^\tau (a_1+r_1)\|_{L^2(\Omega)}\leq Cc_0^\tau \| a_0\|_{H^1(\Psi_y(\Omega))},
\end{align}
for some constant $c_0>0$. For simplicity, we denote $ \rho= \varphi + {\rm i}\psi,u_r= e^{\tau(-\rho+l)}b$.
By (\ref{b4}), we have
\begin{align*}
	\|u_2\|_{L^2(\Omega)}=\||\cdot|^\tau (a_2+r_2-u_r)\|_{L^2(\Omega)}\leq Cc_0^\tau 
\end{align*}
and
\begin{align*}
	\|\nabla u_2\|_{L^2(\Omega)}\leq &\|\tau\nabla \rho e^{\tau\rho}(a_2+r_2-u_r)\|_{L^2(\Omega)}+\|e^{\tau\rho}\left(\nabla a_2 +\nabla  r_2  -\nabla u_r\right)\|_{L^2(\Omega)}\\
	\leq &Cc_0^\tau\tau\|a_2+r_2-u_r\|_{L^2(\Omega)}+c_0^\tau
\|\nabla a_2 +\nabla  r_2  -\nabla u_r\|_{L^2(\Omega)}\\
	\leq &Cc_0^\tau\tau\left(1+\|e^{-\tau k}b\|_{L^2(\Omega)}\right)+c_0^\tau\|\tau(-\nabla\rho+\nabla l)e^{\tau(-\rho+l)}b+e^{\tau(-\rho+l)}\nabla b\|_{L^2(\Omega)}\\
	\leq &Cc_0^\tau\tau.
 \end{align*}	
 Thus, we get
\begin{align}\label{b7}
	\|u_2\|_{H^1(\Omega)}&=\|u_2\|_{L^2(\Omega)}+\|\nabla u_2\|_{L^2(\Omega)}\leq Cc_0^\tau\tau,
\end{align}
for some constant $c_0>0$.

Collecting (\ref{b5}) with (\ref{b6})--(\ref{b7}), we get 
\begin{align*}
\left|\int_\Omega P(x,D)u\overline u_1\,dx\right|	\leq C\tau c_0^{2\tau}\left(e^{-c_1\sigma}+e^{c_2\sigma}\|\Lambda_{q_1}-\Lambda_{q_2}\|^\frac{1}{2}\right)\| a_0\|_{H^1(\Psi_y(\Omega))}.	
\end{align*}
Take $\sigma=c_3\tau$ and choose a constant $c_3 >0$ sufficiently large so that
$$\tau c_0^{2\tau}e^{-c_1\sigma}\leq e^{-c_4\tau}\quad {\rm and}\quad \tau c_0^{2\tau}e^{c_2\sigma}\leq e^{c_5\tau},$$
for some constants $c_4>0$ and $c_5>0$. Thus, we have
\begin{align*}
	\left|\int_\Omega P(x,D)u\overline u_1\,dx\right|	\leq C \left(e^{-c_4\tau}+e^{c_5\tau}\|\Lambda_{q_1}-\Lambda_{q_2}\|^\frac{1}{2}\right)\| a_0\|_{H^1(\Psi_y(\Omega))},
\end{align*}
which completes the proof.
\end{proof}

 It follows from  Lemma \ref{lee1} and (\ref{b8}) that
\begin{align}\label{ide}
\left|\int_ \Omega (q_1-q_2)u_2\overline u_1\,dx\right|\leq C\left(e^{-c_4\tau}+e^{c_5\tau}\|\Lambda_{q_1}-\Lambda_{q_2}\|^\frac{1}{2}\right)\| a_0\|_{H^1(\Psi_y(\Omega))}.
\end{align}
Plugging  (\ref{b9}) and (\ref{htdu}) into (\ref{ide}), we deduce from (\ref{b3}) and (\ref{b4}) that 
\begin{align}\label{q1q2}
&\left|\int_ \Omega (q_1-q_2)a_2\overline a_1\,dx\right|\nonumber\\
=&\left|\int_ \Omega (q_1-q_2)\left[u_2\overline u_1+\overline a_1\left(-r_2+e^{\tau(-\varphi-{\rm i}\psi+l)}b\right)+\overline r_1\left(-a_2-r_2+e^{\tau(-\varphi-{\rm i}\psi+l)}b\right)\right]\,dx\right|\nonumber\\
\leq &\left|\int_ \Omega (q_1-q_2)u_2\overline u_1\,dx\right|+	\| a_1\|_{L^2(\Omega)}\left(\| r_2\|_{L^2(\Omega)}+\| e^{-\tau k}b\|_{L^2(\Omega)}\right)\nonumber\\
&+\| r_1\|_{L^2(\Omega)}\left(\| a_2\|_{L^2(\Omega)}+\|r_2\|_{L^2(\Omega)}\| e^{-\tau k}b\|_{L^2(\Omega)}\right)\nonumber\\
\leq &C \left(e^{-c_4\tau}+e^{c_5\tau}\|\Lambda_{q_1}-\Lambda_{q_2}\|^\frac{1}{2}+\tau^{-\frac{1}{2}}\right)\| a_0\|_{H^1(\Psi_y(\Omega))}\nonumber\\
\leq &C \left(\tau^{-\frac{1}{2}}+e^{c_5\tau}\|\Lambda_{q_1}-\Lambda_{q_2}\|^\frac{1}{2}\right)\| a_0\|_{H^1(\Psi_y(\Omega))}.
\end{align}
Now we consider $\tau_0>0$ such that for all $\tau\geq \tau_0$ the inequality (\ref{q1q2}) and $e^{-c_5\tau}\leq \tau^{-\frac{1}{2}}$ are satisfied. It is a simple matter to check that 
$$\tau:=\frac{1}{4}c_5^{-1}\left|\log \|\Lambda_{q_1}-\Lambda_{q_2}\|\right|\geq\tau_0,$$
whenever
$$\|\Lambda_{q_1}-\Lambda_{q_2}\|\leq e^{-4c_5\tau_0}.$$
Taking $\tau_0$ sufficiently large, we have 
\begin{align*}
	\left|\int_ \Omega (q_1-q_2)a_2\overline a_1\,dx\right|\leq C\left|\log \|\Lambda_{q_1}-\Lambda_{q_2}\|\right|^{-\frac{1}{2}}\| a_0\|_{H^1(\Psi_y(\Omega))}.
\end{align*}
Now if $e^{-4c_5\tau_0}\leq\|\Lambda_{q_1}-\Lambda_{q_2}\|<1,$ it follows from (\ref{b3}) and (\ref{b4}) that
\begin{align*}
	\left|\int_ \Omega (q_1-q_2)a_2\overline a_1\,dx\right|&\leq C\|a_1\|_{L^2(\Omega)}\|a_2\|_{L^2(\Omega)}\leq C(4c_5\tau_0)^{\frac{1}{2}}(4c_5\tau_0)^{-\frac{1}{2}}\| a_0\|_{H^1(\Psi_y(\Omega))}\\
	&\leq C\left|\log \|\Lambda_{q_1}-\Lambda_{q_2}\|\right|^{-\frac{1}{2}}\| a_0\|_{H^1(\Psi_y(\Omega))}.
\end{align*}
Thus, for $\|\Lambda_{q_1}-\Lambda_{q_2}\|<1$, we have
\begin{align*}
	\left|\int_ \Omega (q_1-q_2)a_2\overline a_1\,dx\right|\leq C\left|\log \|\Lambda_{q_1}-\Lambda_{q_2}\|\right|^{-\frac{1}{2}}\| a_0\|_{H^1(\Psi_y(\Omega))}.
\end{align*}
Making a $\Psi_y$-change of variables and considering  (\ref{a1}), (\ref{a2}), (\ref{a3}) and (\ref{b10}),  we obtain
\begin{align*}
 \left| \int_{y^\perp\cap S^{2}} \int_{\Omega\cap \Pi_{y, \eta}}  (q_1-q
_2)\circ \Psi_y^{-1}e^{\overline\Phi_1+\Phi_2}a_0\, dt\,d\theta\,d\eta\right| \leq C  \left|\log \|\Lambda_{q_1}-\Lambda_{q_2}\|\right|^{-\frac{1}{2}}\| a_0\|_{H^1(\Psi_y(\Omega))},
\end{align*}
where $\partial_{\overline{z}}( \overline
\Phi_1+\Phi_2)(\cdot, \eta) =0$. Now we  choose $ \overline
\Phi_1+\Phi_2={\rm i}\lambda z$ to get
\begin{align}\label{b12}
\underset{y\in \partial S^{2}_{>\beta^\prime}}{\sup}\left\| \int_{\Omega\cap \Pi_{y, \eta}} e^{{\rm i}\lambda z}(q_1-q
_2)\circ \Psi_y^{-1}\, dzd\overline{z} \right\|_{H^{-1}(y^\perp\cap S^{2})} \leq  C  \left|\log \|\Lambda_{q_1}-\Lambda_{q_2}\|\right|^{-\frac{1}{2}}.
\end{align}
Since $q_1-q_2=0$ in $\omega$,
 let us extend $q_1-q_2$ by zero
to $\mathbb R^3\backslash\Omega$
 and denote the extension by $q_1-q_2$ again.
Recalling that $z=t+{\rm i}\theta$, we have
\begin{align*}
\int_{\Omega\cap \Pi_{y, \eta}} e^{{\rm i}\lambda z}(q_1-q
_2)\circ \Psi_y^{-1}\, dzd\overline{z} 
&= \int_0^\pi e^{-\lambda\theta}\left[ \int_{-\infty}^\infty e^{{\rm i}\lambda t}  (q_1-q
_2)(e^t \gamma_{y, \eta}(\theta)) dt\right]d\theta\\
&:= \int_0^\pi e^{-\lambda\theta} \mathcal{Q}_\lambda (\gamma_{y, \eta}(\theta))d\theta= (T_\lambda \mathcal{Q}_\lambda)(y, \eta),\qquad  \qquad  
\end{align*}
where $\mathcal{Q}_\lambda$ is defined on $S^{2}_{>\beta^\prime}$ by
\begin{align}\label{b13}
\mathcal{Q}_\lambda (w)=   \int_{-\infty}^\infty e^{{\rm i}\lambda t}  (q_1-q
_2)(e^tw) dt= \widehat{Q(\cdot, w)}(-\lambda), \quad  Q(t, w) := (q_1-q_2)(e^t w).
\end{align}
 In light of Lemma \ref{geo}, $\mathcal{Q}_\lambda$ is compactly supported on $S^{2}_{>\beta}$. Furthermore, by interpolation and (\ref{b12}), we have
\begin{align}\label{b14}
\left\| T_\lambda \mathcal{Q}_\lambda  \right\|_{L^2(\partial_+ S(S^{2}_{>\beta^\prime}) )}&= \left\| T_\lambda \mathcal{Q}_\lambda  \right\|_{L^2(\partial S^{2}_{>\beta^\prime}; L^{2}(y^\perp\cap S^{2}))}\nonumber\\
&\leq C \left\| T_\lambda \mathcal{Q}_\lambda  \right\|_{L^2(\partial S^{2}_{>\beta^\prime}; H^{-1}(y^\perp\cap S^{2}))}^{\frac{\varepsilon}{\varepsilon+1}} \left\| T_\lambda \mathcal{Q}_\lambda  \right\|_{L^2(\partial S^{2}_{>\beta^\prime}; H^{\varepsilon}(y^\perp\cap S^{2}))}^{\frac{1}{\varepsilon+1}}\nonumber\\
&\leq C \left\| T_\lambda \mathcal{Q}_\lambda  \right\|_{L^\infty(\partial S^{2}_{>\beta^\prime}; H^{-1}(y^\perp\cap S^{2}))}^{\frac{\varepsilon}{\varepsilon+1}} \left\| T_\lambda \mathcal{Q}_\lambda  \right\|_{L^2(\partial S^{2}_{>\beta^\prime}; H^{\varepsilon}(y^\perp\cap S^{2}))}^{\frac{1}{\varepsilon+1}}\nonumber\\
 &\leq C  \left|\log \|\Lambda_{q_1}-\Lambda_{q_2}\|\right|^{\frac{-\varepsilon}{2(\varepsilon+1)}} \left\| T_\lambda \mathcal{Q}_\lambda  \right\|_{L^2(\partial S^{2}_{>\beta^\prime}; H^{\varepsilon}(y^\perp\cap S^{2}))}^{\frac{1}{\varepsilon+1}}.
\end{align}
It remains to bound the last term on the right. Since $q_1-q_2\in H^\varepsilon(\mathbb{R}^3)$,  it certainly belongs to $L^1(\mathbb{R}; H^\varepsilon(S^{2}))$, and by Riemann-Lebesgue theorem
\begin{align}\label{b15}
\underset{\lambda>0}{\sup}\left\| \mathcal{Q}_\lambda\right\|_{H^\varepsilon(S^{2})} < +\infty.
\end{align}
By Lemma \ref{bounded}, we have the bound
\[
 \left\| T_\lambda \mathcal{Q}_\lambda  \right\|_{L^2(\partial S^{2}_{>\beta^\prime}; H^{\varepsilon}(y^\perp\cap S^{2}))} \leq C  \left\| \mathcal{Q}_\lambda\right\|_{H^\varepsilon(S^{2})}.
\]
Hence, Lemma \ref{129} and  (\ref{b14}) ensures that 
\begin{align}\label{b16}
\underset{|\lambda|\leq \lambda_0}{\sup} \left\| \mathcal{Q}_\lambda \right\|_{H^{-\frac{1}{2}}(S^{2}_{>\beta})} &\leq C\underset{|\lambda|\leq \lambda_0}{\sup} \left\| T_\lambda  \mathcal{Q}_\lambda\right\|_{L^2(\partial_+S(S^{2}_{>\beta^\prime}))}\nonumber\\
&\leq C \left|\log \|\Lambda_{q_1}-\Lambda_{q_2}\|\right|^{\frac{-\varepsilon}{2(\varepsilon+1)}}  \underset{|\lambda|\leq \lambda_0}{\sup}\left\| T_\lambda \mathcal{Q}_\lambda  \right\|_{L^2(\partial S^{2}_{>\beta^\prime}; H^{\varepsilon}(y^\perp\cap S^{2}))}^{\frac{1}{\varepsilon+1}}\nonumber\\
&\leq C \left|\log \|\Lambda_{q_1}-\Lambda_{q_2}\|\right|^{\frac{-\varepsilon}{2(\varepsilon+1)}} ,
\end{align}
for $\lambda_0>0$ small enough. Once again, an interpolation between the spaces $H^{-\frac{1}{2}}(S^{2}_{>\beta})$ and $H^\varepsilon(S^{2}_{>\beta})$ with  (\ref{b13}), (\ref{b15}), (\ref{b16}) yield 
\[
\underset{|\lambda|\leq \lambda_0}{\sup} \left\| \widehat{Q(\cdot, \cdot)}(-\lambda) \right\|_{L^{2}(S^{2}_{>\beta})} \leq C \left|\log \|\Lambda_{q_1}-\Lambda_{q_2}\|\right|^{\frac{-\varepsilon^2}{(\varepsilon+1)(2\varepsilon+1)}}.
\]
A direct application of Lemma \ref{ap1} with $H=L^2(S^{2}_{>\beta})$ and $f=Q$ shows
\[
\left\|Q \right\|_{L^2(\mathbb{R}; L^2(S^{2}_{>\beta}))} \leq C\left | \log \left | \log  \left \|\Lambda_{q_1}-\Lambda_{q_2}   \right \| \right | \right | ^{-\frac{\varepsilon}{3(\varepsilon+1)}}. 
\]
We end the proof by relating the left-hand side of this estimate with $q_1-q_2$. It can be easily seemed that
\begin{align*}
\|q_1-q_2\|^2_{L^2(\Omega)}&=\int_{\Omega} |q_1(x) - q_2(x) |^2dx\\
&  \leq C \int_{\Omega} |x|^{-3}|q_1(x) - q_2(x) |^2dx \\
& =C\int_{\mathbb{R}} \int_{S^{2}_{>\beta}} |e^t w|^{-3}|(q_1-q_2)(e^t w) |^2e^{3t}dw dt\\
& =C \left\|Q \right\|_{L^2(\mathbb{R}; L^2(S^{2}_{>\beta}))}^2\\
& \leq C\left | \log \left | \log  \left \|\Lambda_{q_1}-\Lambda_{q_2}   \right \| \right | \right |   ^{-\frac{2\varepsilon}{3(\varepsilon+1)}}.
\end{align*}

\section{Proof of Theorem \ref{th2}, \ref{th3}}
 Let $\Omega\subset \mathbb{R}^3$ be a ball so that \eqref{geodesic_coordinates} is fulfilled. We recall the
definition of the DtN map $\Lambda_{A,q}^{\Gamma_+,\Gamma_0}$:
\begin{align}\label{map2}
\begin{split}
\Lambda_{A,q}^{\Gamma_+,\Gamma_0}: H_{\Gamma_+}^{\frac{1}{2}}(\partial \Omega)&\rightarrow H^{-\frac{1}{2}}(\Gamma_0)\\
 f &\mapsto (\partial_\nu + {\rm i}A\cdot \nu)u|_{\Gamma_0},
 \end{split}
\end{align}
the set $H^{\frac{1}{2}}_{\Gamma_+}(\partial\Omega)$ denotes the space consisting of all $f\in H^{\frac{1}{2}}(\partial\Omega)$ such that ${\rm supp}f\subset \Gamma_+$.
For simplicity in notation, we abbreviate 
$\Lambda_{A_1,q_1}^{\Gamma_+,\Gamma_0}-\Lambda_{A_2,q_2}^{\Gamma_+,\Gamma_0}$ as  $\Lambda_{1}-\Lambda_{2}$.

By Proposition \ref{cgo1}, there  exists $u_1\in H^1(\Omega)$ satisfying
$$\mathscr L_{A_1,q_1}u_1=0\quad {\rm in}~\Omega,$$
of the form 
\begin{align}\label{u_1}
	u_1=e^{\tau(-\varphi+{\rm i}\psi)}(a_1+r_1)
\end{align}
with $a_1,r_1$ satisfying \begin{align}\label{d1}
\| a_1\|_{L^2(\Omega)}\leq C\| a_0\|_{H^1(\Psi_y(\Omega))}\quad{\rm and}\quad \| r_1   \|_{L^2(\Omega)} \leq C\tau^{-1} \| a_0\|_{H^1(\Psi_y(\Omega))}.
\end{align}
In addition, the function  $a_1$ has the following form in $\Psi_y$-coordinates 
\begin{align}\label{d4}
	\widetilde{a}_1:=a_1\circ\Psi^{-1}_y=  |g_{S^1}|^{-\frac{1}{4}}\, e^{-\frac{t}{2}}(\sin\theta)^{-\frac{1}{2}}e^{\Phi_1}a_0,
\end{align}
for any arbitrary and fixed $y\in \partial S^{2}_{>\beta^\prime}$ with $\partial_{\overline{z}}\overline a_0=0$ and 
\begin{align}\label{d5}
(\partial_{\overline{z}}\, \overline
\Phi_1)(\cdot, \eta) -\frac{{\rm i}}{2}((A_1)_t +{\rm i}(A_1)_\theta)(\cdot, \eta)=0 \quad \mbox{in}\; \Psi_y(\Omega).
\end{align}
By Proposition \ref{cgo2}, there  exists $u_2\in H^1(\Omega)$ satisfying
\begin{align*}
     \begin{cases}
            \mathscr{L}_{A_2,q_2}u_2=0  & \text{ in } \Omega, \\ u_2|_{\Gamma_+^c} = 0,
     \end{cases}
\end{align*}
of the form 
\begin{align}\label{u_2}
	u_2= e^{\tau(\varphi + {\rm i}\psi)}\left( a_2 + r_2  \right)-e^{\tau l}b
\end{align}
with $a_2,r_2,l,b$ satisfying \begin{align}\label{d2}
\begin{split}
 \| a_2   \|_{W^{\alpha, \infty}(\Omega)} \leq 
C,\quad  \|\partial^{\alpha} r_2   \|_{L^2(\Omega)} \leq C \tau ^{  | \alpha  |-1} ,\quad  |\alpha |	\leq 1,\\
 \| l  \|_{H^1(\Omega)} \leq C, \quad \|\nabla l   \|_{L^\infty(\Omega)}\leq C,\quad \|e^{-\tau k}   \|_{L^2(\Omega)} \leq C\tau^{-1/2}, \quad  \| b   \|_{H^1(\Omega)} \leq C. 
\end{split}
\end{align}
In addition, the function  $a_2$ has the following form in $\Psi_y$-coordinates
	\begin{equation}\label{d6}
\widetilde{a}_2:=a_2\circ\Psi^{-1}_y=   |g_{S^1}|^{-\frac{1}{4}}\, e^{-\frac{t}{2}}(\sin\theta)^{-\frac{1}{2}}e^{\Phi_2}
\end{equation}
 for any arbitrary and fixed $y\in \partial S^{2}_{>\beta^\prime}$ and
\begin{equation}\label{d7}(\partial_{\overline{z}}\, \Phi_2)(\cdot, \eta) +\frac{{\rm i}}{2}((A_2)_t +{\rm i}(A_2)_\theta)(\cdot, \eta)=0 \quad \mbox{in}\; \Psi_y(\Omega).
\end{equation}

Let $v\in H^1(\Omega)$ be the solution to the following problem
\begin{align*}
     \begin{cases}
            \mathscr{L}_{A_1,q_1}v=0  & {\rm in}~ \Omega, \\ v = u_2 &{\rm on}~\partial\Omega.
     \end{cases}
\end{align*}
Then, by defining $u=v- u_2\in H^1(\Omega)$, we get
\begin{align}\label{m3}
	 \begin{cases}
            \mathscr{L}_{A_1,q_1}u=2{\rm i} A\cdot \nabla u_2+g(x)u_2  & {\rm in}~ \Omega, \\ u = 0 &{\rm on}~\partial\Omega,
     \end{cases}
\end{align}
where $ A:=A_1-A_2,  g(x):={\rm i}div( A)+(|A_2|^2-|A_1|^2)- q,  q:=q_1-q_2$.
Since $q_1, q_2\in L^{\infty}(\Omega)$ and $ u_2\in H^1(\Omega), u\in H^1(\Omega)$, we can see that $u\in H^2(\Omega)$ by the theory of elliptic equations. Let $\omega\subset\Omega$ be an arbitrary neighborhood of $\partial\Omega$.
We consider three open subsets $\vartheta_j (j=1,2,3)$ of $\omega$, which are also neighborhoods of $\partial\Omega$ with $C^{\infty}$ boundaries,  such that
$$ \overline{\vartheta}_3\backslash\partial\Omega \subset \vartheta_2 , \quad\overline{\vartheta}_2\backslash\partial\Omega\subset \vartheta_1,\quad  \overline{\vartheta}_1\backslash\partial\Omega\subset \omega,$$
and
$$\partial\Omega\subset \partial\vartheta_j, \quad  j=1,2,3.$$ 
To proceed, we introduce a cut-off function $\chi\in C_0^\infty(\Omega)$ satisfying $0\leq\chi\leq1$ and
\begin{align*}
	\chi(x)=
	\begin{cases}
		0,\quad x\in\vartheta_3\\
		1,\quad x\in  \Omega\backslash\vartheta_2.
	\end{cases}
\end{align*}
Thus, if we put $\widetilde u=\chi u$, we see that $\widetilde u$ is the solution of the following problem
\begin{align}\label{m1}
	 \begin{cases}
            \mathscr{L}_{A_1,q_1}\widetilde u=P(x,D)u+2{\rm i} A\cdot \nabla u_2+g(x)u_2  & {\rm in}~ \Omega, \\\widetilde  u=\partial_\nu\widetilde  u = 0 &{\rm on}~\partial\Omega,
     \end{cases}
\end{align}
where $P(x,D)$ is a first order operator supported in $\vartheta_2\backslash\vartheta_3$ given by 
\begin{align}\label{m4}
	P(x,D)=-\Delta\chi u -2\nabla\chi\cdot\nabla u -2{\rm i}A_1\cdot\nabla\chi u.
\end{align}	
Multiplying the first equation of (\ref{m1}) by $\overline u_1$ and integrating by parts over $\Omega$, we obtain
\begin{align*}
\int_\Omega P(x,D)u\overline u_1\,dx
+\int_ \Omega 2{\rm i} A\cdot \nabla u_2\overline u_1\,dx+\int_ \Omega\left({\rm i}div( A)+|A_2|^2-|A_1|^2
- q\right)u_2\overline u_1\,dx=0,
\end{align*}
where we have used  $\mathscr{L}_{A_1,q_1}u_1=0$ in $\Omega$ and $\widetilde  u=\partial_\nu\widetilde  u = 0$ on $\partial\Omega$.
Since 
$$\int_ \Omega{\rm i}div( A)u_2\overline u_1\,dx=\int_{\partial\Omega} {\rm i} A\cdot\nu u_2\overline u_1\,dS-\int_ \Omega{\rm i} A\cdot\nabla u_2\overline u_1\,dx-\int_ \Omega{\rm i}A\cdot\nabla\overline u_1 u_2\,dx,$$
and $A=0$ on $\partial\Omega$, we get
\begin{align}\label{m2}
\int_\Omega P(x,D)u\overline u_1\,dx
+\int_ \Omega {\rm i} A\cdot \left(\nabla u_2\overline u_1-\nabla\overline u_1 u_2\right)\,dx+\int_ \Omega\left(|A_2|^2-|A_1|^2
- q\right)u_2\overline u_1\,dx=0.	
\end{align}

For simplicity, we denote $ \rho= \varphi + {\rm i}\psi,u_r= e^{\tau(-\rho+l)}b$. Hence the solutions $u_1$ and $u_2$, given by (\ref{u_1}) and (\ref{u_2}), respectively, have the form 
\begin{align}\label{uu}
	u_1=e^{-\tau\overline\rho}(a_1+r_1),\quad u_2=e^{\tau\rho}(a_2+r_2-u_r).
\end{align}
Then we have the following identity:
\begin{lemma}\label{le1}
	Let $u_1, u_2$ be the solutions given by (\ref{u_1}) and (\ref{u_2}), respectively. Then the following identity holds true 
$$	\int_ \Omega  A\cdot \left(\nabla u_2\overline u_1-\nabla\overline u_1 u_2\right)\,dx=\int_ \Omega \left(2\tau  A\cdot\nabla\rho \overline a_1a_2+M_1-M_2\right)\,dx,$$
where $	\|M_j\|_{L^1(\Omega)}\leq C\tau^\frac{1}{2}\| a_0\|_{H^1(\Psi_y(\Omega))},j=1,2,$
for all $\tau\geq \tau_0$ and 	  $\partial_{\overline{z}}\overline a_0=0$.	
\end{lemma}
\begin{proof}
	By (\ref{uu}), we have
\begin{align*}
\nabla u_2\overline u_1=&\left[\tau\nabla\rho e^{\tau\rho}(a_2+r_2-u_r)+e^{\tau\rho}(\nabla a_2+\nabla r_2-\nabla u_r)\right]e^{-\tau\rho}(\overline a_1+\overline r_1)\\
=&\tau\nabla\rho \overline a_1a_2+M_1,
\end{align*}	
where 
\begin{align*}
	M_1=&\tau\nabla\rho \overline a_1r_2+	\tau\nabla\rho (a_2+r_2)\overline r_1-\tau\nabla\rho u_r(\overline a_1+\overline r_1)\\
	&
+\nabla a_2(\overline a_1+\overline r_1)+\nabla r_2(\overline a_1+\overline r_1)-\nabla u_r(\overline a_1+\overline r_1).
\end{align*}	
Using the estimates (\ref{d1}) and (\ref{d2}), we obtain
\begin{align*}
	\|M_1\|_{L^1(\Omega)}\leq &C\left(\tau\|a_1\|_{L^2(\Omega)}\|r_2\|_{L^2(\Omega)}+\tau\|a_2+r_2\|_{L^2(\Omega)}\|r_1\|_{L^2(\Omega)}+\tau\|a_1+r_1\|_{L^2(\Omega)}\|u_r\|_{L^2(\Omega)}\right.\\
	&\left.+(\|\nabla a_2\|_{L^2(\Omega)}+\|\nabla r_2\|_{L^2(\Omega)}+\|\nabla u_r\|_{L^2(\Omega)})\|a_1+r_1\|_{L^2(\Omega)}\right)\\
	\leq &C\left(\| a_0\|_{H^1(\Psi_y(\Omega))}+\tau \| a_0\|_{H^1(\Psi_y(\Omega))}\|e^{-\tau k}b\|_{L^2(\Omega)}+\| a_0\|_{H^1(\Psi_y(\Omega))}\right)\\
	&+C\|\tau(-\nabla\rho+\nabla l)e^{\tau(-\rho+l)}b+e^{\tau(-\rho+l)}\nabla b\|_{L^2(\Omega)}\| a_0\|_{H^1(\Psi_y(\Omega))}\\
	\leq &C\left(1+\tau^\frac{1}{2}+\tau^\frac{1}{2}\right)\| a_0\|_{H^1(\Psi_y(\Omega))}\\
	\leq &C\tau^\frac{1}{2}\| a_0\|_{H^1(\Psi_y(\Omega))}
 \end{align*}	
for all $\tau\geq \tau_0$ and 	  $\partial_{\overline{z}}\overline a_0=0$.
Similarly, we have	
$$\nabla\overline u_1 u_2=-\tau\nabla\rho \overline a_1a_2+M_2,$$
where
\begin{align*}
M_2=&-\tau\nabla\rho\overline a_1r_2 -\tau\nabla\rho(a_2+r_2)\overline r_1+\tau\nabla\rho u_r(\overline a_1+\overline r_1)\\
&+ a_2(\nabla\overline a_1+\nabla\overline r_1)+ r_2(\nabla\overline a_1+\nabla\overline r_1)- u_r(\nabla\overline a_1+\nabla\overline r_1),
\end{align*}	
and
$$	\|M_2\|_{L^1(\Omega)}\leq C\tau^\frac{1}{2}\| a_0\|_{H^1(\Psi_y(\Omega))},$$
for all $\tau\geq \tau_0$ and 	  $\partial_{\overline{z}}\overline a_0=0$.	This completes the proof	\end{proof}
By adopting an argument similar to the proof of Lemma \ref{lee1}, we have
	\begin{align}\label{d3}
	\left|\int_\Omega P(x,D)u\overline u_1\,dx\right|	\leq C\tau \left(e^{-c_7\tau}+e^{c_8\tau}\|\Lambda_1-\Lambda_2\|^\frac{1}{2}\right)\| a_0\|_{H^1(\Psi_y(\Omega))},
\end{align}
	for  some constants $c_7,c_8>0$  and all $\tau \geq \tau_0$,	  $\partial_{\overline{z}}\overline a_0=0$.

In a similar way, we get
\begin{align}\label{m8}
	\left|\int_ \Omega\left(|A_2|^2-|A_1|^2
- q\right)u_2\overline u_1\,dx\right|&\leq C\|e^{-\tau \varphi} u_2\|_{L^2(\Omega)}\|e^{\tau \varphi}\overline u_1\|_{L^2(\Omega)}\nonumber\\
&= C\|a_2 + r_2  -u_r\|_{L^2(\Omega)}\|\overline a_1+\overline r_1\|_{L^2(\Omega)}\nonumber\\
&\leq C\| a_0\|_{H^1(\Psi_y(\Omega))}.
\end{align}

Combining the result of Lemma \ref{le1} and  (\ref{d3}), (\ref{m8}) with the identity (\ref{m2}), we obtain 
\begin{align}\label{m9}
\left|\int_ \Omega   A\cdot\nabla\rho \overline a_1a_2\,dx	\right|&\leq C\left(\tau^{-\frac{1}{2}}+ e^{-c_7\tau}+e^{c_8\tau}\|\Lambda_1-\Lambda_2\|^\frac{1}{2}+\tau^{-1}\right)\| a_0\|_{H^1(\Psi_y(\Omega))}\nonumber\\
&\leq C\left(\tau^{-\frac{1}{2}}+e^{c_8\tau}\|\Lambda_1-\Lambda_2\|^\frac{1}{2}\right)\| a_0\|_{H^1(\Psi_y(\Omega))}.
\end{align}
Now we consider $\tau_0>0$ such that for all $\tau\geq \tau_0$ the inequality (\ref{m9}) and $e^{-c_8\tau}\leq \tau^{-\frac{1}{2}}$ are satisfied. It is a simple matter to check that 
$$\tau:=\frac{1}{4}c_8^{-1}\left|\log \|\Lambda_1-\Lambda_2\|\right|\geq\tau_0,$$
whenever
$$\|\Lambda_1-\Lambda_2\|\leq e^{-4c_8\tau_0}.$$
Taking $\tau_0$ sufficiently large, we have  
\begin{align*}
	\left|\int_ \Omega A\cdot\nabla\rho \overline a_1a_2\,dx	\right|\leq C\left|\log \|\Lambda_1-\Lambda_2\|\right|^{-\frac{1}{2}}\| a_0\|_{H^1(\Psi_y(\Omega))}.
\end{align*}
Now if $e^{-4c_8\tau_0}\leq\|\Lambda_1-\Lambda_2\|<1,$ it follows from (\ref{d1}) and (\ref{d2}) that
\begin{align*}
	\left|\int_ \Omega  A\cdot\nabla\rho \overline a_1a_2\,dx	\right|&\leq C\|a_1\|_{L^2(\Omega)}\|a_2\|_{L^2(\Omega)}\leq C(4c_8\tau_0)^{\frac{1}{2}}(4c_8\tau_0)^{-\frac{1}{2}}\| a_0\|_{H^1(\Psi_y(\Omega))}\\
	&\leq C\left|\log \|\Lambda_1-\Lambda_2\|\right|^{-\frac{1}{2}}\| a_0\|_{H^1(\Psi_y(\Omega))}.
\end{align*}
Thus, for $\|\Lambda_1-\Lambda_2\|<1$, we have
\begin{align*}
	\left|\int_ \Omega  A\cdot\nabla\rho \overline a_1a_2\,dx	\right|\leq C\left|\log \|\Lambda_1-\Lambda_2\|\right|^{-\frac{1}{2}}\| a_0\|_{H^1(\Psi_y(\Omega))}.
\end{align*}
By making a $\Psi_y$-change of variables and considering Lemma \ref{geo} together with  (\ref{d4}), (\ref{d5}), (\ref{d6}) and (\ref{d7}),  we obtain
\begin{align*}
 \left| \int_{y^\perp\cap S^{2}} \int_{\Omega\cap \Pi_{y, \eta}}  ( A_t+{\rm i} A_\theta)e^{ \Phi}\overline a_0\, dt\,d\theta\,d\eta\right| \leq C  \left|\log \|\Lambda_1-\Lambda_2\|\right|^{-\frac{1}{2}}\| a_0\|_{H^1(\Psi_y(\Omega))},
\end{align*}
where  $\partial_{\overline{z}}\overline a_0=0$, $ A=A_1-A_2$, $ \Phi=\overline\Phi_1+\Phi_2$ satisfying
\begin{align}\label{A}
	( \partial_{\overline{z}}\, \Phi )(\cdot, \eta)-\frac{\rm i}{2}( A_t+{\rm i} A_\theta)(\cdot, \eta)=0, \quad \mbox{in} \; \Omega\cap \Pi_{y, \eta},
\end{align}
for each $\eta\in y^\perp\cap S^{2}$. Here $ A_t$ and $ A_\theta$ are the first two components of $ A$ in terms of $\Psi_y$-coordinates defined in Remark \ref{laplace_beltrami_psi}, see (\ref{y1}) and $\Pi_{y, \eta}$ denotes the plane generated by $y$ and $\eta\in y^{\perp}\cap S^{2}$.

Next, similar to the proof of \cite[Theorem A.1]{potenciano2022stability}, it follows from (\ref{A}) that 
for $0<\beta^\prime<\beta<1$  as in Lemma \ref{geo} and $\lambda>0$,  there exists $C(\lambda)>0$ and $t_0\in (0,1)$ such that
\begin{align}\label{m10}
\sup_{y\in \partial S_{>\beta'}^{2} \atop \eta\in y^\perp\cap S^{2}}\left| \int_{\Omega \cap \Pi_{y, \eta}} e^{{\rm i}\lambda (t+{\rm i}\theta)} ( A_t+{\rm i} A_\theta)\, dt\,d\theta \right| \leq  C(\lambda)  \left | \log \left \| \Lambda_1- \Lambda_2 \right \| \right |^{-\frac{t_0}{20}}.
\end{align}
Note that $A=0$ in $\omega$,
 let us extend $A$ by zero
to $\mathbb R^3\backslash\overline\Omega$
 and denote the extension by $A$ again, we deduce from (\ref{y1})
and (\ref{defi_atte_geod_ray_trans}) that
\begin{align*}
 &\int_{\Omega\cap \Pi_{y, \eta}} e^{{\rm i}\lambda (t+{\rm i}\theta)} ( A_t+{\rm i} A_\theta)(t, \theta, \eta) \,dt d\theta\\
  =& \int_0^{\tau(y, \eta)}\int_{\mathbb{R}}  e^{-\lambda \theta+{\rm i}\lambda t} e^t\left( A (e^t  \gamma_{y, \eta}(\theta))\cdot \gamma_{y, \eta}(\theta)+{\rm i} A (e^t \gamma_{y, \eta}(\theta))\cdot \dot{\gamma}_{y, \eta}(\theta)\right)\,dt d\theta\\
 :=& \int_0^{\tau(y, \eta)}e^{-\lambda \theta}
 H_\lambda(\gamma_{y, \eta}(\theta), \dot{\gamma}_{y, \eta}(\theta))d\theta\\
 =& (T_\lambda H_\lambda)(y, \eta),
\end{align*}
where $(y, \eta)\in \partial_+ S(S^{2}_{>\beta^\prime})$ and the function $H_\lambda$ is defined on $S(S^{2}_{>\beta})$ by 
\begin{align*}
H_\lambda(w, \xi)&:=\int_{\mathbb{R}} e^{{\rm i}\lambda t} e^t  w\cdot  A(e^t\, w) dt+{\rm i} \int_{\mathbb{R}} e^{i\lambda t} e^t  m_j(e^t w) dt \xi^j\\
&:=f_\lambda(w)+ {\alpha_{j, \lambda}}(w)\xi^j,\\
&:=f_\lambda(w)+\alpha_\lambda(w,\xi),
\end{align*}
where $A(e^t\, w):=\left(m_1(e^t\, w),m_2(e^t\, w),m_3(e^t\, w)\right)$. The functions $f_\lambda$ and $(\alpha_{j, \lambda})_{j=1}^n$ are compactly supported on $S_{>\beta}^2$.
Set ${A}^*(t, w):= A(e^t w),m^*_j(t,w):=m_j(e^t w)$, $j=1,2,3$, we have
\begin{align}\label{fa}
\begin{split}
f_\lambda(w)&= \int_{\mathbb{R}} e^{{\rm i}\lambda t} e^t  w\cdot {A}^*(t, w) dt \\
\alpha_{j, \lambda} (w)&=  {\rm i} \int_{\mathbb{R}} e^{{\rm i}\lambda t} e^t \, m^*_j(t,w) dt, \quad j=1, 2, 3.
\end{split}
\end{align}
 Combining the fact that $\partial_+ S (S^{2}_{>\beta^\prime})$ has finite measure (see \cite[Remark 2.1]{potenciano2022stability}) with Lemma \ref{bounded} and (\ref{m10}), we deduce that there exist $C:=C(\lambda)>0$ and $t_0\in (0,1)$ such that
\begin{align*}
|\langle (T_\lambda^*\, T_\lambda) H_\lambda, h \rangle_{L^2( S(S^{2}_{>\beta^\prime}))}|&=|  \langle T_\lambda H_\lambda, T_\lambda h \rangle_{L^2(\partial_+ S(S^{2}_{>\beta^\prime}))}  |\\
&\leq \left\| T_\lambda H_\lambda \right\|_{{L^2( \partial_+ S(S^{2}_{>\beta^\prime}))}}\left\|T_\lambda h \right\|_{{L^2( \partial_+ S(S^{2}_{>\beta^\prime}))}}\\
& \leq C(\lambda) \left | \log \left \| \Lambda_1- \Lambda_2\right \| \right |^{-\frac{t_0}{20}}\left\| h \right\|_{{L^2( S(S^{2}_{>\beta^\prime}))}}
\end{align*}
for all  $h\in C^{\infty}_c(S(S^{2}_{>\beta^\prime}))$, which immediately implies
\[
\left\|(T_\lambda^*\, T_\lambda) H_\lambda \right\|_{{L^2( S(S^{2}_{>\beta^\prime}))}} \leq C(\lambda) \left | \log \left \| \Lambda_1- \Lambda_2 \right \| \right |^{-\frac{t_0}{20}},
\]
where $T_\lambda^*$ denotes the adjoint operator of $T_\lambda$.
 
Now we shall show how the solenoidal structure emerges when computing the left-hand side of this estimate. We will make a Hodge decomposition to  $\alpha_\lambda$ in $S^{2}_{>\beta}$. Since $\delta_{S^{2}}\alpha_\lambda \in H^{-1}(S^{2}_{>\beta})$, we deduce that there exists $\ss\in H^{1}_0(S^{2}_{>\beta})$ solving the equation
\begin{align*}
     \begin{cases}
           \Delta_{S^{2}} \ss= \delta_{S^{2}} \alpha_\lambda,  &  \mbox{in}\,\, S^{2}_{>\beta} \\
           \ss=0, & \mbox{on} \, \, \partial S^{2}_{>\beta}.
     \end{cases}
\end{align*}
The existence (and uniqueness) of such $ \ss$ is given by \cite[Lemma 1]{Stefanov2008A}. We shall write $\alpha_\lambda= \alpha_\lambda^s + d \ss$, where $\alpha_\lambda^s=\alpha_\lambda- d \ss$ and $\delta_{S^{2}}\alpha_\lambda^s=0$. From the vanishing condition of $\ss$ on $\partial S^{2}_{>\beta}$ and the compact support property of $\alpha_{j, \lambda}$, $f_\lambda$ ($j=1,2, 3$), all of them can be extended by zero on $S^{2}_{>\beta^\prime}\setminus S^{2}_{>\beta}$. We still denote these extensions by the same letter. In particular $(f_\lambda + \lambda  \ss, \alpha_\lambda -d \ss)$ is a solenoidal pair, see Definition \ref{def}, and since $T_\lambda (\lambda  \ss + d \ss)=0$, we obtain
\[
T_{\lambda}^*\,T_{\lambda} (H_\lambda)= T_{\lambda}^*\,T_{\lambda}\left( (f_\lambda + \lambda  \ss) + (\alpha_\lambda - d \ss)\right).
\]
By Lemma \ref{sta}, there exists $\lambda_0$ such that for all $0\leq \lambda\leq \lambda_0$, we get
\[
\left\|f_\lambda + \lambda  \ss \right\|_{H^{-1}(S^{2}_{>\beta})} + \left\|\alpha_{\lambda} - d \ss \right\|_{H^{-1}(\Lambda^1S^{2}_{>\beta})} \leq C(\lambda) \left | \log \left \| \Lambda_1- \Lambda_2 \right \| \right |^{-\frac{t_0}{20}}.
\]
A standard interpolation between the spaces $H^{-2}(\Lambda^1 S^{2}_{>\beta})$ and $L^{2}(\Lambda^1 S^{2}_{>\beta})$, and $H^{-2}(\Lambda^2 S^{2}_{>\beta})$ and $L^{2}(\Lambda^2 S^{2}_{>\beta})$, yields
\begin{equation}\label{m11}
\underset{|\lambda|\leq \lambda_0}{\sup} \left( \left\|df_\lambda + \lambda \alpha_\lambda \right\|_{H^{-1}(\Lambda^1 S^{2}_{>\beta})} + \left\| d\alpha_{\lambda} \right\|_{H^{-1}(\Lambda^2S^{2}_{>\beta})} \right) \leq C\left | \log \left \| \Lambda_1- \Lambda_2 \right \| \right |^{-\frac{t_0}{10}}.
\end{equation}
Similar to \cite{potenciano2022stability}, we get
\begin{align*}
df_\lambda + \lambda \alpha_\lambda &=\left( \int_{\mathbb{R}} e^{{\rm i}\lambda t} e^t\left( w_j \partial_{w_k} m^*_j(t,w)- \partial_t m^*_k(t,w)\right) dt  \right) dw_k\\
&=\left(  \widehat{\upsilon_k(\cdot, w)}(-\lambda)\right)dw_k, \quad k=1,2, 3,\\
d\alpha_\lambda &= \left(  \int_{\mathbb{R}} e^{i\lambda t} e^t\left( \partial_{w_k}m^*_j(t, w) - \partial_{w_j}m^*_k(t,w) \right)dt \right)dw_j dw_k\\
&= \left(  \widehat{ \varrho_{jk}(\cdot, w)}(-\lambda)\right)dw_j dw_k, \quad j, k=1,2, 3,\\
\end{align*}
where
\begin{align*}
	\upsilon_k(t,w) &:= e^t\left( w_j \partial_{w_k} m^*_j(t,w)- \partial_t m^*_k(t,w)\right),  \quad k=1,2, 3. \\
  \varrho_{jk}(t,w)& :=  e^t\left( \partial_{w_k}m^*_j(t, w) - \partial_{w_j}m^*_k(t,w) \right),  \quad j, k=1,2, 3.
\end{align*}
Since $\upsilon_k, \varrho_{jk}\in L^1(\mathbb{R}; H^\varepsilon(S^{2}))$ for all $ j, k=1,2,3$, an application of Riemann-Lebesgue theorem yields
\[
\left\|\widehat{ \upsilon_k(\cdot, \cdot)}(-\lambda)\right\|_{H^\varepsilon(S^{2})}+ \left\|\widehat{  \varrho_{jk}(\cdot, \cdot)}(-\lambda)\right\|_{H^\varepsilon(S^{2})} \leq C,\quad  \lambda >0,
\] 
 where the implicit constant is uniform in $\lambda$. An interpolation between the spaces $H^{-1}(S^2_{> \beta})$ and $H^\varepsilon(S^2_{> \beta})$ combined with  (\ref{m11}) yield us
\begin{align*}
\underset{|\lambda|\leq \lambda_0}{\sup} \left( \left\| \widehat{\upsilon_k(\cdot, \cdot)}(-\lambda) \right\|_{L^{2}(S^{2}_{>\beta})} +  \left\| \widehat{\varrho_{jk}(\cdot, \cdot)}(-\lambda) \right\|_{L^{2}(S^{2}_{>\beta})}\right)
\leq C  \left | \log \left \| \Lambda_1- \Lambda_2 \right \| \right |^{-\frac{t_0}{10(1+\varepsilon)}}.
\end{align*}
A direct application of Lemma \ref{ap1} with $H=L^2(S^{2}_{>\beta})$ and first with $f= \upsilon_k$ and later with $f=\varrho_{jk}$ allows us to deduce 
\begin{equation}\label{last_hopefully}
\begin{aligned}
&\left\|\upsilon_k \right\|_{L^2(\mathbb{R}; L^2(S^{2}_{>\beta}))} + \left\|\varrho_{jk} \right\|_{L^2(\mathbb{R}; L^2(S^{2}_{>\beta}))}  \leq C \left |  \log \left | \log  \left \|\Lambda_{1}- \Lambda_{2}    \right \| \right |  \right | ^{-\frac{\varepsilon}{3(\varepsilon+1)}},
\end{aligned}
\end{equation}
for each $j,k=1, 2, 3$. The left-hand side of this estimate is related to $dA$ with $ A=A_1-A_2$. Indeed, by using the chain rule combined with \eqref{det}, we get 
\begin{align*}
\left\| dA_1-dA_2 \right\|_{L^2(\Omega)}^2&= \sum_{j,k=1}^3\int_{\Omega} | \partial_j A_k - \partial_k A_j |^2dx \\
&\leq C \sum_{j,k=1}^3\int_{\Omega}|x|^{-3} | \partial_j A_k - \partial_k A_j |^2dx \\
& = C  \sum_{j,k=1}^3 \int_{\mathbb{R}} \int_{S^{2}_{>\beta}} |e^t w|^{-3}| (\partial_j A_k - \partial_k A_j)(e^t w) |^2 e^{3t} dw\, dt \\
& \lesssim  \sum_{k=1}^3\left\|\upsilon_k \right\|_{L^2(\mathbb{R}; L^2(S^{2}_{>\beta}))}^2 +  \sum_{j,k=1}^3\left\|\varrho_{jk} \right\|_{L^2(\mathbb{R}; L^2(S^{2}_{>\beta}))}^2.
\end{align*} 
This estimate, combined with \eqref{last_hopefully}, ends the proof of Theorem \ref{th2}.

As for the proof of Theorem \ref{th3}, we can discuss similarly to \cite[Theorem 1.5]{potenciano2022stability}.

\section*{Acknowledgements}

    The research of XZ was supported in part by National Key R\&D Program of China under grant 2023YFA1009002.

The research of GY was supported in part by NSFC grants 11771074 and National Key R\&D Program of China (No. 2020YFA0714102 and No. 2021YFA1003400).

 \appendix
 \section{}
In this section, we introduce some properties of the 
 attenuated geodesic ray
transform.

\begin{lemma}[{\cite[Lemma 2.2]{potenciano2022stability}}]\label{bounded}
Let $\lambda\in \mathbb{R}$ and $\varepsilon \in [0,1]$. The attenuated geodesic ray transform $T_\lambda$ defined by \eqref{defi_atte_geod_ray_trans} is a bounded operator from $H^\varepsilon (S(S^{2}_{>\beta^\prime}))$ to $H^\varepsilon(\partial_+S(S^{2}_{>\beta^\prime}))$.
\end{lemma}

\begin{definition}[{\cite[Definition 2.3]{potenciano2022stability}}]
	\label{def}
We say that a pair $(f, \alpha)\in L^2(S^{2}_{>\beta^\prime})\times L^2( \Lambda^1S^{2}_{>\beta^\prime})$ ($f$ is a function and $\alpha$ an $1$-form on $S^{2}_{>\beta^\prime}$) is a {\bf solenoidal pair} if $\delta_{S^{2}}\alpha=0$. Here $S^{2}$ is equipped with the canonical metric of $\mathbb{R}^3$ and $\delta_{S^{2}}$ denotes the divergence operator on $S^{2}$.
\end{definition}

\begin{lemma}[{\cite[Theorem 2.5]{potenciano2022stability}}]\label{sta}
Let $0<\beta'<\beta<1$. Then there exist $\lambda_0>0$ and $C>0$ such that for all $0\leq \lambda \leq \lambda_0$ one has the following estimate
\begin{equation}
\left\| f \right\|_{H^{-1}(S^{2}_{>\beta})} + \left\| \alpha \right\|_{H^{-1}(\Lambda^1S^{2}_{>\beta})}  \leq C \left\| T_\lambda^*\,T_\lambda [f, \alpha] \right\|_{{L^{2}( S(S^{2}_{>\beta'}))}}
\end{equation}
for all solenoidal pair $(f, \alpha)$ which are compactly supported on $S^{2}_{>\beta}$. 
\end{lemma}

\begin{lemma}[{\cite[Theorem 2.8]{potenciano2022stability}}]\label{129}
Let $0<\beta^\prime <\beta<1$ be as given in Lemma \ref{geo}. Then there exist $\lambda_0>0$ and $C>0$ such that for all $0\leq \lambda \leq \lambda_0$ one has the following estimate
\[
\left\| f \right\|_{H^{-\frac{1}{2}}(S^{2}_{>\beta})} \leq C \left\| T_\lambda (f)\right\|_{L^2(\partial_+S(S^{2}_{>\beta^\prime}))}
\]
for all $f\in L^2(S^{2}_{>\beta^\prime})$ which are compactly supported on $S^{2}_{>\beta}$. 
\end{lemma}
\begin{lemma}[{\cite[Lemma B.4]{potenciano2022stability}}]\label{ap1}
Let $H$ be a Hilbert space and $\varepsilon\in (0,1]$, there exists a positive constant $C$, depending on $\varepsilon$, such that for all $K>0$, all $0<\lambda_0\leq 1$ and all functions $f\in L^1_{comp}(\mathbb{R}; H)\cap H^\varepsilon(\mathbb{R};H)$ with values in $H$ such that
\[
\left\|f \right\|_{L^1(\mathbb{R}; H)} + \left\|f \right\|_{H^\varepsilon(\mathbb{R}; H)} \leq K,
\]
we have
\[
\left\|f \right\|_{L^2(\mathbb{R}; H)} \leq C \max(1,K)^2 e^{2L\lambda_0} \lambda_0^{-\frac{1}{2} - 2\varepsilon} \left|  \log \underset{|\lambda|\leq \lambda_0}{\sup} \left\| \hat{f}(\lambda)\right\|_H \right|^{-\frac{\varepsilon}{3(\varepsilon+1)}},
\]
where ${\rm supp}  f \subset [-L, L]$.
\end{lemma}


\begin{thebibliography}{99}

%\bibitem{alessandrini1988stable}
%G. Alessandrini, Stable determination of conductivity by boundary measurements, Appl. Anal., 27 (1988), 153-172.
\bibitem{alessandrini2012single}
G. Alessandrini and K. Kim, Single-logarithmic stability for the Calder\'on problem with local data, J. Inverse Ill-Posed Probl., 20 (2012), 389-400.
%\bibitem{alessandrini2009stability}G. Alessandrini, L. Rondi, E. Rosset and S. Vessella, The stability for the Cauchy problem for elliptic equations, Inverse Problems, 25 (2009), 123004, 47 pp.

\bibitem{ammari2004reconstruction}
H. Ammari and G. Uhlmann, Reconstruction of the potential from partial Cauchy data for the Schr\"odinger equation, Indiana Univ. Math. J., 53 (2004), 169-183.

%\bibitem{astala2005calderons}
%K. Astala, L. P\"aiv\"arinta  and M. Lassas, Calder\'on's inverse problem for anisotropic conductivity in the plane, Comm. Partial Differential Equations, 30 (2005), 207-224.
%\bibitem{baudouin2015stability}
%L. Baudouin, S. Ervedoza and A. Osses, Stability of an inverse problem for the discrete wave equation and convergence results, J. Math. Pures Appl., (9) 103 (2015), 1475-1522.
\bibitem{bellassoued2009logarithmic}
M. Bellassoued and M. Choulli, Logarithmic stability in the dynamical inverse problem for the Schr\"odinger equation by arbitrary boundary observation, J. Math. Pures Appl., 91 (2009), 233-255.

\bibitem{mbellassoued2009stability}
M. Bellassoued, M. Choulli and M. Yamamoto, Stability estimate for an inverse wave equation and a multidimensional Borg-Levinson theorem, J. Differential Equations, 247 (2009), 465-494.




\bibitem{bellassoued2021stably}
M. Bellassoued and O. B. Fraj, Stably determining time-dependent convection-diffusion coefficients from a partial Dirichlet-to-Neumann map, Inverse Problems, 37 (2021), 045011, 35 pp.
\bibitem{bellassoued2008inverse}
M. Bellassoued, O. Imanuvilov and M. Yamamoto, Inverse problem of determining the density and two Lam\'e coefficients by boundary data, SIAM J. Math. Anal., 40 (2008), 238-265.

\bibitem{bellassoued2006logarithmic}
M. Bellassoued and M. Yamamoto, Logarithmic stability in determination of a coefficient in an acoustic equation by arbitrary boundary observation, J. Math. Pures Appl., (9) 85 (2006), 193-224.


\bibitem{joud2009stability}
H. Ben Joud, A stability estimate for an inverse problem for the Schr\"odinger equation in a magnetic field from partial boundary measurements, Inverse Problems, 25 (2009), 045012, 23 pp.
\bibitem{bukhgeim2002recovering}
A. L. Bukhgeim and G. Uhlmann, Recovering a potential from partial Cauchy data, Comm. Partial Differential Equations, 27 (2002), 653-668.
\bibitem{calderon2006inverse}
A. P. Calder\'on, On an inverse boundary value problem, Comput. Appl. Math, 25 (2006), 133-138.
\bibitem{caro2014stability}
P. Caro, D. D. S. Ferreira and A. Ruiz, Stability estimates for the Radon transform with restricted data and applications, Adv. Math., 267 (2014), 523-564.
\bibitem{caro2016sef}
P. Caro, D. D. S. Ferreira and A. Ruiz, Stability estimates for the Calder\'on problem with partial data, J. Differential Equations, 260 (2016), 2457-2489.

\bibitem{caro2015stability}
P. Caro and V. Pohjola, Stability estimates for an inverse problem for the magnetic
Schr\"odinger operator, International Math. Research Notices, 21 (2015), 11083-11116.

\bibitem{chung2014partial}
F. Chung,  A partial data result for the magnetic Schr\" odinger inverse problem, Anal. PDE, 7 (2014),  117-157.
%\bibitem{emanuilov1995controllability}
%O. Y. \`Emanuilov, Controllability of parabolic equations, Mat. Sb., 186 (1995),  109-132.
\bibitem{fathallah2007stability}
I. K. Fathallah, Stability for the inverse potential problem by the local Dirichlet-to-Neumann map for the Schr\"odinger equation, Appl. Anal., 86 (2007),  899-914.
\bibitem{ferreira2007}
D. D. S. Ferreira, C. E. Kenig, J. Sj\"ostrand and G. Uhlmann, Determining a magnetic
Schr\"odinger operator from partial Cauchy data, Comm. Math. Phys., 271 (2007), 467-488.
%\bibitem{Fursikov1996Control}
% A. V. Fursikov and O. Y. Imanuvilov, Controllability of Evolution Equations, Lecture Notes Series, 34. Seoul National University, Research Institute of Mathematics, Global Analysis Research Center, Seoul, 1996.

\bibitem{heck2006stability}
H. Heck and J.-N. Wang, Stability estimates for the inverse boundary value problem by partial Cauchy data,  Inverse Problems, 22 (2006), 1787-1796.
\bibitem{heck2016optimal}
H. Heck and J.-N. Wang, Optimal stability estimate of the inverse boundary value problem by partial measurements, Rend. Istit. Mat. Univ. Trieste, 48 (2016), 369-383.

\bibitem{imanuvilov2011inverse}
O. Y. Imanuvilov, G. Uhlmann and M. Yamamoto, Inverse boundary value problem by measuring Dirichlet data and Neumann data on disjoint sets, Inverse Problems, 27 (2011), 085007, 26 pp.

\bibitem{isakov2007uniqueness}
V. Isakov, On uniqueness in the inverse conductivity problem with local data, Inverse Probl. Imaging, 1 (2007), 95-105.
\bibitem{kenig2014calderon}
C. Kenig and M. Salo, The Calder\'on problem with partial data on manifolds and applications, Anal. PDE, 6 (2013), 2003-2048.
\bibitem{kenig2014recent}
C. Kenig and M. Salo, Recent progress in the Calder\'on problem with partial data, in: Inverse problems and applications, in: Contemp. Math., 615, Amer. Math. Soc., Providence, RI, 2014, 193-222.
\bibitem{sjostrand2007calderon}
C. Kenig, J. Sj\"ostrand and G. Uhlmann, The Calder\'on problem with partial data,  Ann. of Math., 165 (2007), 567-591.
\bibitem{kian2023partial}
Y. Kian, K. Krupchyk and G. Uhlmann, Partial data inverse problems for quasilinear conductivity equations, Math. Ann., 385 (2023),  1611-1638.
\bibitem{krupchyk2014}
K. Krupchyk and G. Uhlmann, Uniqueness in an inverse boundary problem for a magnetic
Schr\"odinger operator with a bounded magnetic potential, Comm. Math. Phys., 327 (2014),
993-1009.
\bibitem{krupchyk2016calderon}
K. Krupchyk and G. Uhlmann, The Calder\'on problem with partial data for conductivities with 3/2 derivatives, Comm. Math. Phys., 348 (2016), 185-219.
\bibitem{krupchyk2019stability}
K. Krupchyk and G. Uhlmann, Stability estimates for partial data inverse problems for Schr\"odinger operators in the high frequency limit, J. Math. Pures Appl., 126 (2019), 273-291.

\bibitem{krupchyk2019partial}
K. Krupchyk and G. Uhlmann, Partial data inverse problems for semilinear elliptic equations with gradient nonlinearities, Math. Res. Lett., 27 (2020),  1801-1824.
\bibitem{nakamura1995global}
 G. Nakamura, Z. Sun and G. Uhlmann, Global identifiability for an inverse problem for the
Schr\"odinger equation in a magnetic field, Math. Ann., 303 (1995), 377-388.
\bibitem{potenciano2016stability}
L. Potenciano-Machado and  A. Ruiz,  Stability estimates for a magnetic Schr\"odinger operator with partial data, Inverse Probl. Imaging, 12 (2018), 1309-1342.
\bibitem{potenciano2022stability}
L. Potenciano-Machado, A. Ruiz and L. Tzou, Stability estimates for the magnetic Schr\" odinger operator with partial measurements,  J. Differential Equations, 321 (2022), 475-521. 


\bibitem{ruland2019quantitative}
A. R\"uland and M. Salo, Quantitative Runge approximation and inverse problems, Int. Math. Res. Not., IMRN 2019, 6216-6234.
\bibitem{Stefanov2008A}
P. Stefanov, A sharp stability estimate in tensor tomography, J. Phys., 124 (2008) 012007.

\bibitem{sun1993an}
Z. Sun, An inverse boundary value problem for the Schr\"odinger operator with vector potentials, Trans. Amer. Math. Soc., 338 (1992), 953-969.
\bibitem{sylvester1987global}
J. Sylvester and G. Uhlmann, A global uniqueness theorem for an inverse boundary value problem, Ann. of Math., 125 (1987), 153-169.
\bibitem{tzou2008stability}
L. Tzou, Stability estimates for coefficients of the magnetic Schr\"odinger equation from full
and partial boundary measurements, Comm. Partial Differential Equations, 33 (2008), 1911-1952.
\bibitem{zhao2023stability}
X. Zhao and G. Yuan, Stability estimates for an inverse problem for Schr\"odinger operators at high frequencies from arbitrary partial boundary measurements, Inverse Problems, 39 (2023), 125009, 21 pp.



\end{thebibliography}
\end{document}